\documentclass[final,onefignum,onetabnum]{siamart250211}

\usepackage{amsfonts,amssymb,mathtools,booktabs,graphicx,microtype,xurl}
\newsiamremark{remark}{Remark}

\newcommand{\R}{\mathbb{R}}
\newcommand{\Hh}{\mathcal{H}}
\newcommand{\Acal}{\mathcal{A}}
\newcommand{\Tb}{\underline{T}_k}
\newcommand{\norm}[1]{\left\lVert #1 \right\rVert}
\newcommand{\ip}[2]{\left\langle #1, #2 \right\rangle}
\newcommand{\eps}{\varepsilon}
\DeclareMathOperator{\spec}{spec}
\DeclareMathOperator{\dist}{dist}
\DeclareMathOperator{\ran}{ran}
\DeclareMathOperator{\rank}{rank}
\DeclareMathOperator{\col}{col}
\DeclareMathOperator{\diag}{diag}
\DeclareMathOperator{\tridiag}{tridiag}
\DeclareMathOperator{\triu}{triu}

\newcommand{\TheTitle}{Repeated Lanczos eigenvectors as reflections in Plato's cave}
\newcommand{\TheShortTitle}{Repeated Lanczos eigenvectors in Plato's cave}
\newcommand{\TheAuthors}{A. V. Knyazev}

\headers{\TheShortTitle}{\TheAuthors}

\title{\TheTitle}

\author{Andrew V. Knyazev\thanks{Department of Mathematical and Statistical Sciences, University of Colorado Denver, Denver, CO 80217-3364, USA (\email{andrew.knyazev@ucdenver.edu}).}}

\ifpdf
\hypersetup{
  pdftitle={\TheTitle},
  pdfauthor={Andrew V. Knyazev}
}
\fi

\begin{document}

\maketitle

\begin{abstract}
In finite-precision symmetric Lanczos without reorthogonalization, global orthogonality among stored Krylov vectors can fail and clustered ``ghost'' Ritz values can emerge near simple eigenvalues of a nonzero real symmetric matrix, yet the corresponding physical Ritz vectors can repeatedly approximate the same eigenvector direction. We~analyze this phenomenon simultaneously at the scalar-recurrence and physical-vector levels by viewing an inexact Lanczos trajectory as the linear shadow of an exact Lanczos process on a lifted Hilbert space, establishing two complementary regimes. First, in a strict zero-leakage regime modeled on Plato's allegory of the cave, fix disjoint spectral bands of common radius around the eigenvalues. One~run-independent scalar multiplication operator of minimal uniform multiplicity one simultaneously realizes every admissible finite-horizon run whose certified radii lie strictly inside these bands via a run-dependent starting state and finite-rank oblique projection, intertwining each band with its physical eigenspace while compressing the operator exactly to the input matrix. Second, a model-independent polynomial obstruction shows that strict band isolation amplifies any nonzero measured monomial defect exponentially in the step count by the inverse relative band radius, giving an exact-rational Chebyshev observation-norm lower bound above ten to the 151st power on a 24-step binary32 benchmark; an exact identity links each defect to local round-off residuals, and infinite-multiplicity self-adjoint point spectra leave this obstruction unchanged. Relaxing zero leakage yields a balanced finite self-adjoint dilation with exact compression, square-root-of-horizon observation norm, explicit cross-band leakage bounds, and quantitative Ritz-vector angle bounds explaining near-collinear physical ghost eigenvectors.
\end{abstract}



\section{Introduction}\label{sec:intro}
When the symmetric three-term Lanczos recurrence is executed in floating-point arithmetic without reorthogonalization on a real symmetric matrix $A=A^T\in\R^{N\times N}$, rounding errors \cite[eqs.~(15)--(23)]{Paige1976} can trigger a well-known chain of events, with Ritz values stabilizing and observed to repeat after loss of orthogonality \cite[Theorem~3.1 and p.~256]{Paige1980}. As extreme Ritz pairs converge, orthogonality among the stored Lanczos vectors is typically lost; the iteration can continue beyond step $N$ until breakdown and spawn multiple tightly clustered Ritz values---commonly called \emph{ghosts}---near already converged simple eigenvalues of $A$. Write $Av_i=\lambda_i v_i$ for the simple eigenvalues $\lambda_1<\cdots<\lambda_N$ and orthonormal eigenvectors, $\Pi_i=v_iv_i^T$, $g_i=\min_{\ell\ne i}|\lambda_\ell-\lambda_i|$, and $g=\min_i g_i$ (with $g_1=g=+\infty$ for $N=1$). For a fixed horizon $k$, let $\widehat Q=[\widehat q_1,\ldots,\widehat q_{k+1}]$ contain the nonzero stored columns, let $Q$ contain their unit-norm normalizations, and let $T_j$ be the recorded symmetric tridiagonal matrix after $j\le k$ steps. Norms denote Euclidean vector and induced operator norms, and $M(:,j)$ and $M(:,1:j)$ denote column $j$ and columns $1$ through $j$ of a matrix $M$. Remarkably, when the corresponding tridiagonal eigenvectors $y^{(1)},y^{(2)},\dots$ of $T_j$ (which are mutually orthogonal in $\R^j$) are mapped back to $\R^N$ through the non-orthogonal stored Lanczos basis $\widehat Q(:,1:j)$, the resulting physical Ritz vectors $x^{(\ell)}=\widehat Q(:,1:j)y^{(\ell)}$ can be nearly collinear with the \emph{same} physical eigenvector $v_i$ of $A$, provided their norms are nonzero and their residuals are small relative to spectral separation.

Classical finite-precision theory explains crucial parts of this behavior. Paige's error analysis \cite[eqs.~(15)--(23)]{Paige1976} and \cite[eq.~(3.9) and Theorem~3.1]{Paige1980} connected local rounding errors and loss of orthogonality to Ritz convergence, and his triangular Gram decomposition \cite{Paige2009} embeds any unit-norm vector sequence into an exact orthogonal matrix. In his augmented Lanczos run, a block observation recovers the physical columns through the terminal step \cite[Corollary~3.2, eqs.~(3.24)--(3.25)]{Paige2010}. Greenbaum~also showed that the tridiagonal matrices $T_k$ generated by a slightly perturbed Lanczos recurrence coincide with exact Lanczos tridiagonal matrices for a larger self-adjoint operator whose eigenvalues lie in intervals around the spectrum $\spec(A)$, and under separation compared squared physical components with sums of squared model components \cite[Theorem~1$'$, eqs.~(7.31) and (8.21)]{Greenbaum1989}. More recently, Chen \cite[eqs.~(5.5)--(5.7), Theorem~5.7]{Chen2026} combined Paige's triangular Gram lift with an explicit symmetric perturbation of the Kronecker-product block-repeated matrix $I_{k+1}\otimes A$ (with $I_{k+1}$ the $(k+1)\times(k+1)$ identity matrix) to realize $k$ steps of inexact Lanczos as an exact finite-dimensional Lanczos run on clusters around $\spec(A)$. Summing the block rows of that same run recovers the normalized columns.

At the same time, contraction defect dilations and norm-preserving symmetric completions \cite{Schaeffer1955,Davis1984} provide a natural geometric language for relating compressed non-orthogonal vectors to orthogonal states in a larger Hilbert space. Under their regularity and small-error hypotheses, Chen and Trogdon obtain a nearby non-negative measure matching moments through degree $2k-1$ when the relative density correction has supremum norm below one \cite[Theorem~3.1]{ChenTrogdon2023}. For the original starting vector's spectral measure and sufficiently small error they also obtain a perturbed start on $A$ \cite[Corollary~3.2]{ChenTrogdon2023}. Sinha bounds the numerical rank of a group of physical Ritz vectors using residuals and spectral separation \cite[Corollary~7, sec.~7.7]{Sinha}. From that geometric viewpoint, we ask a fundamental operator-theoretic question: \emph{can both the scalar tridiagonal matrices $T_k$ and the non-orthogonal physical vectors $\widehat Q$ of inexact Lanczos runs be realized simultaneously as linear shadows of an exact Lanczos process on a single absolutely continuous Hilbert-space operator for a family of runs, with exact band intertwining and compression to $A$, and how does the spectral geometry of the shadow map govern repeated physical Ritz vectors?}

In this work, we answer this question qualitatively and quantitatively by developing an operator-dilation framework inspired by Plato's \emph{Allegory of the Cave} (\emph{Republic}, Book~VII, 514a--517c), in which the nonzero shadows of orthogonal lifted vectors supported in one spectral band are collinear in the corresponding one-dimensional physical eigenspace. Our main contributions are threefold:

\emph{Controlled-leakage dilation and repeated Ritz vectors (\cref{sec:balanced}).} \mbox{Building}~on Paige's lift \cite{Paige2009}, Davis's norm-preserving symmetric completion \cite{Davis1984}, and Chen's block lift \cite{Chen2026} (with standard floating-point kernel error bounds via \cite{Higham2002}), we construct a self-adjoint dilation $B_{\mathrm b}\in\R^{N(k+2)\times N(k+2)}$, an isometry $J_{\mathrm b}:\R^N\to\R^{N(k+2)}$, an orthonormal lifted basis $U_{\mathrm b}$, and observation $D_{\mathrm b}=\sqrt{2(k+1)}\,J_{\mathrm b}^T$ that simultaneously reproduce the exact Lanczos recurrence, recover the normalized stored columns $D_{\mathrm b}U_{\mathrm b}=Q$, compress $B_{\mathrm b}$ \emph{exactly} to $A$ ($J_{\mathrm b}^T B_{\mathrm b} J_{\mathrm b}=A$), for perturbation radius $0\le\delta<g/2$ bound incoming cross-band leakage by $\sqrt{2(k+1)}\,\delta/(g_i-\delta)$, and yield explicit physical Ritz-vector residual and angle bounds (\cref{thm:balanced,thm:ritz-transfer,cor:overlap}).

\emph{Universal scalar zero-leakage realization (\cref{sec:plato}).} For a radius $0<r<g/2$ above the supremum of the family's certified radii, set $I_i=[\lambda_i-r,\lambda_i+r]$ and $\Lambda=\bigcup_i I_i$. Combining smooth truncated-moment densities and Jacobi recurrences \cite{GolubWelsch1969,diDio2025} with multiplication-operator spectral theory and minimum-norm Hilbert-space interpolation \cite{Teschl2009,WangXu2021}, we prove \emph{Plato's Cave Theorem} (\cref{thm:plato}): one fixed scalar multiplication operator $(\Acal_* f)(t)=t f(t)$ on $\Hh_*=L^2(\Lambda,dt)$ of minimal uniform spectral multiplicity one serves \emph{every} admissible $k$-step run $s$ in a family $\mathcal{S}$ via a run-dependent unit starting function $b_s$, exact Lanczos vectors $\phi_j^{(s)}$, an isometry $L_s:\R^N\to\Hh_*$, an observation $D_s:\Hh_*\to\R^N$, and rank-$N$ oblique projection $P_s=L_s D_s$ that recover the raw stored vectors $D_s\phi_j^{(s)}=\widehat q_j^{(s)}$ (superscripts identify the run), compress $\Acal_*$ exactly to $A$, and intertwine each spectral projection $E_i f=\mathbf{1}_{I_i}f$ (with $\mathbf{1}_{I_i}$ the indicator of $I_i$) with $\Pi_i$ at \emph{zero} cross-band leakage ($D_s E_i=\Pi_i D_s$). More generally, \cref{thm:plato} admits an arbitrary target matrix $V_s\in\R^{N\times(k+1)}$ for the same recorded scalar recurrence by changing $D_s$: its mathematical content lies in meeting band isolation, isometric right-invertibility, and exact compression to $A$ simultaneously on one fixed multiplicity-one operator (within $\sqrt{5}$ of the minimum zero-leak observation norm for a fixed representing density; Remark~\ref{rem:plato-optimality}), while leaving physical Ritz directions undetermined unless $\norm{D_s}$ or the physical recurrence residual is controlled.

\emph{Quantitative zero-leak obstruction and conservation of ill-conditioning (\cref{sec:obstruction}).} Using spectral calculus and Chebyshev polynomial bounds \cite{Teschl2009,DLMF}, we prove a model-independent multi-band Chebyshev lower bound (\cref{thm:obstruction}) demonstrating that strict band isolation can force $\norm{P_s}=\norm{D_s}$ to grow like $(r/\norm{A})^{-k}$ times an \emph{a posteriori} degree-$k$ polynomial defect. In \cref{thm:leak-point}, we derive an exact algebraic identity expressing each such defect as a polynomially weighted combination of local recurrence residuals, derive a necessary incoming-leakage bound at a prescribed observation norm for each degree $1\le d\le k$, and prove that infinite-dimensional self-adjoint eigenspaces leave the obstruction unchanged. Together, \cref{thm:plato,thm:obstruction} act as a complementary pair: in Plato's analogy, the infinite-dimensional ideal world can map onto an arbitrary finite-dimensional physical reality $V_s$, yet ironically, mapping onto the actually observed floating-point reality at zero leakage incurs astronomical conditioning costs---casting a quantitative shadow on Plato's pure cave concept itself and motivating the controlled-leakage dilation of \cref{sec:balanced}.

The remainder of the paper is organized as follows. \Cref{sec:motivation} motivates the lifted-shadow geometry and contrasts zero-leak and leaky observations. \Cref{sec:prelim} establishes notation and summarizes finite-lift and truncated-moment ingredients; Appendix~\ref{app:certificates} proves the specific certificates used here. \Cref{sec:balanced} proves our controlled-leakage balanced dilation and physical Ritz-vector angle bounds. \Cref{sec:plato} proves Plato's Cave Theorem on scalar $L^2(\Lambda,dt)$. \Cref{sec:obstruction} establishes the Chebyshev zero-leak obstruction, local-error identity, incoming-leakage relaxation, and point-spectrum invariance. \Cref{sec:experiments} presents compact numerical and exact-rational experiments, and Appendix~\ref{app:technical} provides auxiliary technical proofs.

\section{Conceptual picture: Plato's cave and cross-band leakage}\label{sec:motivation}
Consider~$k$ steps of inexact symmetric Lanczos on $A=A^T\in\R^{N\times N}$ with simple eigenvalues $\lambda_1<\dots<\lambda_N$ and orthonormal eigenvectors $v_1,\dots,v_N$. Once $k\ge N$ or loss of orthogonality occurs among the stored vectors $\widehat q_1,\dots,\widehat q_{k+1}$, no small perturbation $A+\delta A$ on $\R^N$ can explain the full recorded run as an exact Euclidean-orthogonal Lanczos process, because $\R^N$ admits at most $N$ mutually orthogonal nonzero vectors and changing $A$ leaves the inner products of the stored vectors unchanged (even though individual Ritz pairs can retain small standard backward errors, and $T_k$ alone for $k\le N$ is unitarily realizable by a block-diagonal direct sum $T_k\oplus C$, with a symmetric $(N-k)\times(N-k)$ block $C$, without guaranteeing proximity to $A$).

Instead, let $\Hh$ be a real Hilbert space with inner product $\ip{\cdot}{\cdot}$ and operator adjoint $^*$, let $\Acal=\Acal^*$ be a bounded self-adjoint operator on $\Hh$, let $b=\phi_1\in\Hh$ be a unit starting vector generating orthonormal exact Lanczos vectors $\phi_1,\dots,\phi_{k+1}$ with the recorded diagonal and off-diagonal recurrence coefficients $(\alpha_j,\beta_j)_{j=1}^k$, and let $D:\Hh\to\R^N$ be a bounded linear observation map satisfying $D\phi_j=\widehat q_j$ (or $D\phi_j=q_j=\widehat q_j/\norm{\widehat q_j}$). This~factorization cleanly separates two aspects of the dynamics:
\begin{enumerate}
\item \emph{Scalar recurrence and ghost Ritz values.} The tridiagonal matrix $T_j$ ($1\le j\le k$) depends \emph{only} on the pair $(\Acal,b)$ and is completely independent of $D$. If $\spec(\Acal)\subseteq\Lambda_\delta:=\bigcup_{i=1}^N[\lambda_i-\delta,\lambda_i+\delta]$, polynomial approximation on this band union describes scalar convergence, but the enclosure alone does not determine when ghosts appear; with $I$ denoting the identity operator or matrix of ambient dimension, $e_j$ the $j$th standard coordinate vector, and $\dist(x,S):=\inf_{s\in S}|x-s|$, any Ritz pair $T_j y=\theta y$ ($\norm{y}=1$) has lifted Ritz vector $\psi=\sum_{\ell=1}^j y_\ell\phi_\ell$ with exact lifted residual $\zeta=\norm{(\Acal-\theta I)\psi}=\beta_j|e_j^T y|$, forcing $\dist(\theta,\spec A)\le\delta+\zeta$.
\item \emph{Physical vectors as linear shadows.} Although distinct lifted Ritz vectors $\psi^{(1)},\psi^{(2)}$ for two ghosts of the same $T_j$ near $\lambda_i$ are orthogonal in $\Hh$, both concentrate spectrally on the $i$th Borel spectral band projection $E_i=\mathbf{1}_{[\lambda_i-\delta,\lambda_i+\delta]}(\Acal)$ under the preceding spectral enclosure when $\theta$ lies near $\lambda_i$ and $\zeta$ is small relative to its distance from the other bands. Here $\ran$ denotes the range of an operator and $\operatorname{span}\{\cdot\}$ denotes linear span. Following Plato's cave metaphor, if $D$ maps the entire infinite- or multi-dimensional band subspace $\ran E_i$ onto the one-dimensional physical eigenspace $\ran\Pi_i=\operatorname{span}\{v_i\}$, then orthogonal lifted vectors in $\ran E_i$ cast \emph{collinear} physical shadows along $v_i$ whenever their images are nonzero. In the full-support scalar model with $N\ge 2$, a nonzero finite Krylov vector has positive mass on every band. Its observed direction depends on the lifted residual, separation, observation norm, and norm of its image (\cref{eq:samemodellocal}).
\end{enumerate}

Note first that $D$ cannot be an unscaled orthogonal projection: if $P=P^*=P^2$ on $\Hh$ satisfies $\norm{P\phi_j}=1$ for orthonormal $\phi_j$, then $\norm{(I-P)\phi_j}^2=1-\norm{P\phi_j}^2=0$, forcing $P\phi_j=\phi_j$ and $\ip{P\phi_i}{P\phi_j}=\delta_{ij}$ (with $\delta_{ij}$ the Kronecker delta). Thus recovering unit-scale, non-orthogonal vectors can use either a scaled orthogonal compression $J^*\phi_j=c\,q_j$ for an isometry $J:\R^N\to\Hh$ ($0<c<1$, $J^*J=I_N$) or, equivalently at unscaled amplitude, an unbounded-in-principle amplification $D=J^*/c$ completed to an idempotent rank-$N$ oblique projection $P=LD$ using an isometry $L:\R^N\to\Hh$ ($L^*L=DL=I_N$, $\norm{P}=\norm{D}=1/c$), after enlarging $\Hh$ if needed. The square-root defect construction uses the positive semidefinite square root of a contraction's defect in Sch\"affer \cite[p.~322, defect formula $(I-T^*T)^{1/2}$]{Schaeffer1955}.

A central finding of this paper is the sharp dichotomy between \emph{exact band isolation} (zero cross-band leakage, $DE_i=\Pi_i D$) and \emph{controlled cross-band leakage} (an upper bound on $\eps_i:=\norm{v_i^T D(I-E_i)}$). Requiring $DE_i=\Pi_i D$ makes every shadow from band $i$ point strictly along $v_i$ and allows a single universal operator $\Acal_*$ on $L^2(\Lambda,dt)$ to serve all runs simultaneously (\cref{thm:plato}). However, for $h(t)=((t-\lambda_i)/\norm{A})^k$ with $\norm A>0$, exact isolation forces $v_i^T Dh(\Acal)b=v_i^T DE_i h(\Acal)b$, whose norm is bounded by $\norm{D}(r/\norm{A})^k$, whereas the physical left-hand side, denoted $\ell_{i,k}$, equals a polynomial combination of local rounding residuals. Its magnitude must be measured: upper round-off bounds alone do not exclude cancellation. Thus strict zero leakage forces $\norm{D}\ge|\ell_{i,k}|(\norm{A}/r)^k$. At a prescribed observation norm, \cref{eq:monomial-leak} gives a necessary lower bound on incoming leakage. Separately, the balanced construction recovers the normalized columns with $\norm{D_{\mathrm b}}=\sqrt{2(k+1)}$ and gives upper bounds on leakage and physical Ritz-vector angles (\cref{thm:balanced,thm:ritz-transfer}).

\section{Notation, spectral certificates, and lifted ingredients}\label{sec:prelim}
\mbox{Retaining}~the matrix $A=A^T\in\R^{N\times N}$, $\lambda_1<\dots<\lambda_N$, $v_i$, $\Pi_i=v_i v_i^T$, $g_i$, and $g$ from \cref{sec:intro}, put $a=\norm{A}>0$ ($A\ne 0$). Here $\norm{\cdot}=\norm{\cdot}_2$ denotes the Euclidean $2$-norm and induced spectral norm, $\norm{\cdot}_F$ the Frobenius norm, $I_n$ (or $I$) the $n\times n$ identity, $\diag(\cdot)$, $\rank(\cdot)$, $\ker(\cdot)$, and $\dim(\cdot)$ diagonal matrices, rank, kernel, and dimension, $S^\perp$ and $|_S$ orthogonal complement and restriction, and $X\succeq 0$ (resp.\ $X\succ 0$) symmetric positive semidefiniteness (resp.\ definiteness), with $X\preceq Y\iff Y-X\succeq 0$. For nonzero $u,w\in\R^N$, the acute angle between $\operatorname{span}\{u\}$ and $\operatorname{span}\{w\}$ satisfies $\sin\angle(u,w)=\sqrt{1-(u^T w/(\norm{u}\norm{w}))^2}$ (in particular, $\sin\angle(x,v_i)=\norm{(I-\Pi_i)(x/\norm{x})}$).

Fix $k\ge 1$, put $m=k+1$, and let $\mathcal{S}$ index a nonempty family of nonterminated $k$-step runs. Run $s\in\mathcal{S}$ (suppressing $s$ for a fixed run) has nonzero stored vectors $\widehat Q=[\widehat q_1,\dots,\widehat q_m]\in\R^{N\times m}$ and scalars $\alpha_1,\dots,\alpha_k\in\R$, $\beta_1,\dots,\beta_k>0$ ($\beta_0=0$, zero-index vector terms omitted). Put $d_j=\norm{\widehat q_j}>0$, $q_j=\widehat q_j/d_j$, $Q=[q_1,\dots,q_m]$, \mbox{$Q_j=Q(:,1:j)$}, and \mbox{$\widehat Q_j=\widehat Q(:,1:j)$} ($1\le j\le k$), writing $M(1:j,1:j)$ for leading $j\times j$ blocks, $v_{1:k}$ for length-$k$ vector prefixes, $\col$ for vertical stacking, and $\triu(M,1)$ for strict upper triangles. Define the symmetric tridiagonal matrices $T_k=\tridiag(\beta_{j-1},\alpha_j,\beta_j)\in\R^{k\times k}$ (diagonal $\alpha_j$, off-diagonal $\beta_j$, with $T_j=T_k(1:j,1:j)$), $\Tb=\col(T_k,\beta_k e_k^T)\in\R^{m\times k}$, and $Z_m=\tridiag(\beta_{j-1},\alpha_j,\beta_j)\in\R^{m\times m}$ with $\alpha_m:=0$. For any target $V\in\R^{N\times m}$ (in particular $V=Q$ or $V=\widehat Q$), define $V_k=V(:,1:k)$ and its local residual
\begin{equation}\label{eq:matrixrec}
  F_V := AV_k - V\Tb \in \R^{N\times k}, \qquad F := F_Q = [f_1,\dots,f_k], \qquad \widehat F := F_{\widehat Q} = [\widehat f_1,\dots,\widehat f_k],
\end{equation}
together with the local recurrence-error and one-step orthogonality scalars
\begin{equation}\label{eq:fp}
  f := \max_{1\le j\le k}\norm{f_j}, \qquad p := \max_{1\le j\le k}|\beta_j q_j^T q_{j+1}|, \qquad \mu := \sqrt{4kp^2 + 2k(k-1)f^2}.
\end{equation}
For any $\rho_*\ge0$, write $\Lambda_{\rho_*}=\bigcup_{i=1}^N[\lambda_i-\rho_*,\lambda_i+\rho_*]$; when a continuous band radius $r>0$ is fixed, we write $I_i=[\lambda_i-r,\lambda_i+r]$ and $\Lambda:=\Lambda_r=\bigcup_{i=1}^N I_i$.

\begin{definition}\label{def:certificate}
A scalar $\delta_s\ge 0$ is an \emph{admissible spectral certificate} for run $s\in\mathcal{S}$ if there exist a real symmetric matrix $B_s$ and orthonormal $u_1^{(s)},\dots,u_m^{(s)}$ ($u_0^{(s)}=0$) with $\spec(B_s)\subseteq\Lambda_{\delta_s}$ and $B_s u_j^{(s)}=\beta_{j-1}^{(s)}u_{j-1}^{(s)}+\alpha_j^{(s)}u_j^{(s)}+\beta_j^{(s)}u_{j+1}^{(s)}$ ($1\le j\le k$).
\end{definition}

We now record the two foundational ingredients that supply explicit finite-dimensional admissible certificates and smooth interval moment densities. The classical ingredients are identified below; proofs of the explicit adaptations and constants are given in Appendix~\ref{app:certificates}. Write the Gram decomposition of $Q$, Chen's repeated application of Paige's triangular construction defining the lift $U_+$ on $\R^{Nm}$ ($A_0:=I_m\otimes A$), and its lifted residual $E$ as
\begin{equation}\label{eq:U-E}
\begin{gathered}
  Q^T Q = I_m + R + R^T, \quad R = \triu(Q^T Q,1), \quad C = (I_m+R)^{-1}, \quad K = I_m - C,\\
  U_+ = \col(QC,\,QCK,\,\dots,\,QCK^{m-1})\in\R^{Nm\times m},\\
  U = U_+(:,1:k), \qquad E = A_0 U - U_+\Tb.
\end{gathered}
\end{equation}
Define also the block-sum map $D_{\mathrm{sum}}(x_0,\dots,x_{m-1})=\sum_{r=0}^{m-1}x_r$ and diagonal isometry $Jx=m^{-1/2}(x,\dots,x)$, so $D_{\mathrm{sum}}=\sqrt{m}\,J^T$ and $\norm{D_{\mathrm{sum}}}=\sqrt{m}$.

\begin{proposition}[Finite lift and symmetric completion]\label{prop:finite-known}
The Gram identity is Paige~\textup{\cite[Theorem~2.1]{Paige2009}}; the stacked lift is Chen~\textup{\cite[eq.~(5.6) and Lemma~5.3]{Chen2026}}; the norm-preserving completion uses Davis~\textup{\cite[Existence Theorem, p.~3, and completion formula, p.~6]{Davis1984}}. For any recorded $k$-step run, $U_+$ in \cref{eq:U-E} satisfies $U_+^T U_+=I_m$ and $D_{\mathrm{sum}}U_+=Q$ (since $K^m=0$), and $G:=U^T E$ is symmetric. Moreover, the minimum operator norm over all symmetric $\Delta'\in\R^{Nm\times Nm}$ satisfying $\Delta' U=-E$ equals $\norm{E}$. Put $E_\perp=(I-UU^T)E$, $Q_0=(\norm{E}^2 I_k-G^2)^{1/2}$, and $K_0=E_\perp Q_0^\dagger$, where $\dagger$ denotes the Moore--Penrose inverse. The minimum is attained by the rank-at-most-$2k$ perturbation
\begin{equation}\label{eq:Delta-opt}
  \Delta_{\mathrm{opt}} = -UGU^T - E_\perp U^T - UE_\perp^T + K_0 G K_0^T, \qquad \norm{\Delta_{\mathrm{opt}}} = \norm{E},
\end{equation}
(taking $\Delta_{\mathrm{opt}}=0$ if $E=0$). Consequently, $B=B_{\mathrm{opt}}:=A_0+\Delta_{\mathrm{opt}}$ is symmetric, generates the exact Lanczos basis $U_+$ and coefficients $(\alpha_j,\beta_j)_{j=1}^k$ from $U_+ e_1=\col(q_1,0,\dots,0)$, pairs its sorted eigenvalues within $\norm{E}$ of the $m$-fold repeated eigenvalues of $A$, and admits the explicit \emph{a posteriori} certificates
\begin{equation}\label{eq:optcert}
  \delta = \norm{E}, \qquad \delta = \norm{E}_F, \qquad \text{or}\qquad \delta = 2kf + 4k\sqrt{\frac{4k^2+3k-1}{3}}\,\mu.
\end{equation}
For $d>\norm E$, put $Q_d=(d^2I_k-G^2)^{1/2}$ and $K_d=E_\perp Q_d^{-1}$. Replacing $K_0$ by $K_d$ in \cref{eq:Delta-opt} defines an interior completion $\Delta_d$ with $\Delta_dU=-E$ and $\norm{\Delta_d}\le d$; its corner block is $E_\perp G(d^2I_k-G^2)^{-1}E_\perp^T$.
Under rounding-to-nearest arithmetic with no overflow or underflow, unit round-off $u$, and the sequential kernels and normalization specified in Appendix~\ref{app:certificates}, put $\gamma_n=nu/(1-nu)$ for $nu<1$, $\rho(A)=\lVert\,|A|\,\rVert_2/a\in[1,\sqrt{N}]$ (entrywise absolute value $|A|$). If $(N+2)u\le 1/100$ and $\eps:=6\gamma_{N+2}\rho(A)\le 1/(100k)$, the derivation in Appendix~\ref{app:certificates} gives the explicit \emph{a priori} admissible certificate $\delta_k = 64k^2\bigl(1+4\sqrt{2/3}\,k(k+1)\bigr)\eps a$.
\end{proposition}

\begin{remark}\label{rem:reduced-zero-block}
In \cref{prop:finite-known}, omitting the norm-preserving corner block $K_0 G K_0^T$ recovers Chen's zero-block perturbation $\Delta_0=-EU^T-UE^T+UGU^T$ \cite[eq.~(5.10)]{Chen2026}, whose norm obeys the sharp bound
\[
  \norm{\Delta_0} \le \min\left\{\frac{\norm{G}+\sqrt{\norm{G}^2+4\norm{E_\perp}^2}}{2},\ \frac{2}{\sqrt{3}}\norm{E}\right\};
\]
the first bound uses the two block norms separately. The uniform factor $2/\sqrt3$ is the norm of deleting a corner of a $2\times2$ block matrix (triangular truncation up to permutations) \cite[Exercises~3.6.7--3.6.8]{Bhatia2007}, \cite[Theorem~4.2, $n=2$]{Levene2014}. Appendix~\ref{app:certificates} gives a direct symmetric proof. Replacing the uniform multiplier by one in \cref{eq:Delta-opt} scales the corresponding Frobenius, local-error, and \emph{a priori} bounds by $\sqrt3/2$. Given the coefficients, the $k\times k$ sums for $E^TE$ and $G$ use $F^TF$, $F^TQ_k$, $R(1:k,1:k)$, and the terminal scalar $\beta_k q_k^Tq_{k+1}$ (see the triangular commutator in Appendix~\ref{app:certificates}), avoiding any $Nm\times Nm$ matrix allocation.
\end{remark}

\begin{proposition}[Positive interval density and recorded recurrence]\label{prop:moments-known}
The~moment representation uses di~Dio~\textup{\cite[Theorem~2.5 and Corollary~3.1]{diDio2025}}; moment-to-recurrence conversion uses Golub--Welsch~\textup{\cite[eqs.~(1.1), (2.1)--(2.2), and (4.1)--(4.3)]{GolubWelsch1969}}. Let $\delta\ge 0$ be an admissible spectral certificate for a nonterminated $k$-step run ($\beta_1,\dots,\beta_k>0$) via $(B,u_1)$, and let $r>\delta$. Because $u_1,\dots,u_m$ are orthonormal, the discrete spectral probability measure $\mu$ of $(B,u_1)$ is supported in the interior of $\Lambda=\bigcup_{i=1}^N[\lambda_i-r,\lambda_i+r]$ with at least $m=k+1$ support points, so its truncated moment vector $(\int t^\ell\,d\mu(t))_{\ell=1}^{2k}$ lies in the interior of the probability moment body $\operatorname{conv}\{(t,t^2,\dots,t^{2k}):t\in\Lambda\}$ over $\Lambda$ (where $\operatorname{conv}$ denotes convex hull). \mbox{Consequently,}~there exists a bounded, infinitely differentiable ($C^\infty$) probability density $w(t)$ on $\Lambda$, bounded below by a strictly positive constant on $\Lambda$, such that $\int_\Lambda t^\ell w(t)\,dt = \int t^\ell\,d\mu(t)$ for all $0\le\ell\le 2k$. Equivalently, exact Lanczos on multiplication by $t$ in $L^2(\Lambda,w(t)\,dt)$ starting from $p_0\equiv 1$ produces orthonormal polynomials $p_0,\dots,p_k$ with the exact recorded coefficients $(\alpha_j,\beta_j)_{j=1}^k$.
\end{proposition}

When band isolation is relaxed in a Hilbert-space realization $(\Hh,\Acal,D)$ having spectral projections $E_i=\mathbf{1}_{I_i}(\Acal)$, we distinguish three leakage measures: \emph{isometric-embedding leakage} $\norm{(I-E_i)Jv_i}$ and $\norm{(I-\Pi_i)J^*E_i}$ for an isometry $J:\R^N\to\Hh$; \emph{outgoing observed leakage} $\norm{(I-\Pi_i)DE_i}$; and \emph{incoming observed leakage} $\eps_i:=\norm{v_i^T D(I-E_i)}$. Exact zero-leak correspondence means $DE_i=\Pi_i D$ for every band $1\le i\le N$.

\section{Controlled-leakage realization and repeated physical Ritz vectors}\label{sec:balanced}
In \cref{prop:finite-known}, the block-sum observation $D_{\mathrm{sum}}U_+=Q$ only satisfies approximate operator compression $\norm{J^T B J - A}=\norm{J^T\Delta_{\mathrm{opt}}J}\le\delta$. Appending a single $N$-dimensional balancing block restores \emph{exact} Rayleigh--Ritz compression to $A$ at observation norm $\sqrt{2(k+1)}$ while keeping cross-band leakage proportional to $\delta/g_i$.

\begin{theorem}[Balanced controlled-leakage dilation]\label{thm:balanced}
Let $(B,\Delta,U_+)$ be a finite symmetric realization on $\R^{Nm}$ as in \cref{prop:finite-known} (with $\Delta=\Delta_{\mathrm{opt}}$ or $\Delta_0$) and $\delta\ge\norm{\Delta}$. Set $J=\col(I_N,\dots,I_N)/\sqrt{m}$, $H=J^T\Delta J\in\R^{N\times N}$, $\kappa_{\mathrm b}=\sqrt{2m}=\sqrt{2(k+1)}$, and define on $\R^{N(k+2)}$
\begin{equation}\label{eq:balanced}
  B_{\mathrm b} := B \oplus (A-H), \qquad J_{\mathrm b} := \frac{1}{\sqrt{2}}\begin{bmatrix}J\\ I_N\end{bmatrix}, \qquad U_{\mathrm b} := \begin{bmatrix}U_+\\ 0\end{bmatrix}, \qquad D_{\mathrm b} := \kappa_{\mathrm b} J_{\mathrm b}^T.
\end{equation}
Then $B_{\mathrm b}=B_{\mathrm b}^T$, $J_{\mathrm b}^T J_{\mathrm b}=I_N$, $\norm{D_{\mathrm b}}=\kappa_{\mathrm b}$, exact Lanczos on $B_{\mathrm b}$ from $U_{\mathrm b}e_1$ produces the orthonormal basis $U_{\mathrm b}$ and recorded coefficients $(\alpha_j,\beta_j)_{j=1}^k$, $\spec(B_{\mathrm b})\subseteq\Lambda_\delta$, and
\begin{equation}\label{eq:balancedexact}
\begin{gathered}
  J_{\mathrm b}^T B_{\mathrm b} J_{\mathrm b} = A, \qquad D_{\mathrm b} U_{\mathrm b} = Q,\\
  \norm{B_{\mathrm b} J_{\mathrm b} - J_{\mathrm b} A} \le \delta, \qquad \norm{A D_{\mathrm b} - D_{\mathrm b} B_{\mathrm b}} \le \kappa_{\mathrm b}\delta.
\end{gathered}
\end{equation}
If $N\ge 2$, $\delta<g/2$, and $E_i^{\mathrm b}=\mathbf{1}_{[\lambda_i-\delta,\lambda_i+\delta]}(B_{\mathrm b})$, then for every $1\le i\le N$,
\begin{equation}\label{eq:balanced-incoming}
  \norm{(I-E_i^{\mathrm b})J_{\mathrm b} v_i} \le \frac{\delta}{g_i-\delta}, \qquad
  \eps_i^{\mathrm b} := \norm{v_i^T D_{\mathrm b}(I-E_i^{\mathrm b})} \le \frac{\kappa_{\mathrm b}\delta}{g_i-\delta},
\end{equation}
\begin{equation}\label{eq:balanced-band}
  \norm{(I-\Pi_i)J_{\mathrm b}^T E_i^{\mathrm b}} \le \min\!\left\{\Bigl(\sum_{j\neq i}\frac{\delta^2}{(|\lambda_j-\lambda_i|-\delta)^2}\Bigr)^{\!1/2},\; \frac{\sqrt{\min(N-1,k+2)}\,\delta}{g_i-\delta}\right\}.
\end{equation}
\end{theorem}
\begin{proof}
Relative to $A_{0,\mathrm b}:=A_0\oplus A$, the symmetric perturbation is $\Delta_{\mathrm b}=\Delta\oplus(-H)$ with $\norm{H}=\norm{J^T\Delta J}\le\norm{\Delta}\le\delta$, so $\norm{\Delta_{\mathrm b}}\le\delta$ and Weyl's inequality gives $\spec(B_{\mathrm b})\subseteq\Lambda_\delta$. Because $A_{0,\mathrm b}J_{\mathrm b}=J_{\mathrm b}A$, we have $\norm{B_{\mathrm b}J_{\mathrm b}-J_{\mathrm b}A}=\norm{\Delta_{\mathrm b}J_{\mathrm b}}\le\delta$, and transposing and scaling by $\kappa_{\mathrm b}$ gives $\norm{AD_{\mathrm b}-D_{\mathrm b}B_{\mathrm b}}\le\kappa_{\mathrm b}\delta$. Direct block evaluation yields $J_{\mathrm b}^T B_{\mathrm b}J_{\mathrm b}=\frac{1}{2}(A+H)+\frac{1}{2}(A-H)=A$, while appending the zero $N$-block preserves the exact Lanczos recurrence on $U_{\mathrm b}$ and gives $D_{\mathrm b}U_{\mathrm b}=\sqrt{m}\,J^T U_+=D_{\mathrm{sum}}U_+=Q$.

Assume now that $N\ge 2$ and $\delta<g/2$. Since $\norm{(B_{\mathrm b}-\lambda_i I)J_{\mathrm b}v_i}\le\delta$ and the complement $\spec(B_{\mathrm b})\setminus[\lambda_i-\delta,\lambda_i+\delta]$ lies at distance at least $g_i-\delta$ from $\lambda_i$, spectral calculus gives $\norm{(I-E_i^{\mathrm b})J_{\mathrm b}v_i}\le\delta/(g_i-\delta)$. Because $I-E_i^{\mathrm b}$ is symmetric, $\norm{v_i^T D_{\mathrm b}(I-E_i^{\mathrm b})}=\kappa_{\mathrm b}\norm{(I-E_i^{\mathrm b})J_{\mathrm b}v_i}$, proving \cref{eq:balanced-incoming}. Likewise, for $j\neq i$, the separation $\dist(\lambda_j,[\lambda_i-\delta,\lambda_i+\delta])\ge |\lambda_j-\lambda_i|-\delta$ gives $\norm{E_i^{\mathrm b}J_{\mathrm b}v_j}\le\delta/(|\lambda_j-\lambda_i|-\delta)$; expanding $(I-\Pi_i)J_{\mathrm b}^T z$ ($z\in\ran E_i^{\mathrm b}$, $\norm{z}=1$) in $\{v_j\}_{j\neq i}$ yields the sum-of-squares bound in \cref{eq:balanced-band}. Finally, take an orthonormal eigenbasis $\{\psi_r\}_{r=1}^{k+2}$ of $\ran E_i^{\mathrm b}$ ($B_{\mathrm b}\psi_r=\xi_r\psi_r$, $|\xi_r-\lambda_i|\le\delta$). Then $(\xi_r-\lambda_j)\psi_r^T J_{\mathrm b}v_j$ equals $\psi_r^T(B_{\mathrm b}J_{\mathrm b}-J_{\mathrm b}A)v_j$ and $|\xi_r-\lambda_j|\ge g_i-\delta$, so
\[
  \norm{(I-\Pi_i)J_{\mathrm b}^T E_i^{\mathrm b}}_2 \le \frac{\norm{E_i^{\mathrm b}(B_{\mathrm b}J_{\mathrm b}-J_{\mathrm b}A)(I-\Pi_i)}_F}{g_i-\delta} \le \frac{\sqrt{\min(N-1,k+2)}\,\delta}{g_i-\delta},
\]
since $\rank(I-\Pi_i)=N-1$, $\rank E_i^{\mathrm b}=k+2$, and $\norm{B_{\mathrm b}J_{\mathrm b}-J_{\mathrm b}A}_2\le\delta$.
\end{proof}

\begin{remark}\label{rem:balanced-oblique}
If an idempotent oblique projection on one Hilbert space is also desired in \cref{thm:balanced}, adjoining a copy $\widetilde B_{\mathrm b}=B_{\mathrm b}\oplus A$ on $\R^{N(k+3)}$ with $\widetilde J_{\mathrm b}=\col(J_{\mathrm b},0)$, $W_{\mathrm b}=\col(0,0,I_N)$, $c_{\mathrm b}=1/\kappa_{\mathrm b}$, $L_{\mathrm b}=c_{\mathrm b}\widetilde J_{\mathrm b}+\sqrt{1-c_{\mathrm b}^2}\,W_{\mathrm b}$, and $\widetilde D_{\mathrm b}=\kappa_{\mathrm b}\widetilde J_{\mathrm b}^T$ yields $\widetilde P_{\mathrm b}=L_{\mathrm b}\widetilde D_{\mathrm b}=\widetilde P_{\mathrm b}^2$, $\norm{\widetilde P_{\mathrm b}}=\kappa_{\mathrm b}$, and $L_{\mathrm b}^T\widetilde B_{\mathrm b}L_{\mathrm b}=\widetilde D_{\mathrm b}\widetilde B_{\mathrm b}L_{\mathrm b}=A$ with zero extra leakage.
\end{remark}

\paragraph{Unequal balancing weights}
In \cref{thm:balanced}, if $0<\bar h\le\delta$ and $\norm H\le\bar h$, set $t=\delta/(\delta+\bar h)$ and replace the two-block construction by
\[
\begin{gathered}
 B_t=B\oplus\left(A-\frac{tH}{1-t}\right),\qquad
 J_t=\col(\sqrt t\,J,\sqrt{1-t}\,I_N),\\
 U_t=\col(U_+,0),\qquad D_t=\sqrt{m/t}\,J_t^T.
\end{gathered}
\]
The recurrence, recovery $D_tU_t=Q$, compression $J_t^TB_tJ_t=A$, and spectral enclosure in $\Lambda_\delta$ hold, with
$\norm{D_t}=\sqrt{m(1+\bar h/\delta)}\le\sqrt{2m}$ and incoming leakage at most $\norm{D_t}\delta/(g_i-\delta)$ when $\delta<g/2$.
Indeed, the compression defects cancel, $tH+(1-t)(-tH/(1-t))=0$, and $\norm{tH/(1-t)}\le\delta$; the proof of \cref{thm:balanced} then applies. If $H=0$, use $B,J,U_+,D_{\mathrm{sum}}$ directly, giving observation norm $\sqrt m$. For~$\bar h=\norm H>0$, the budget $t\norm H/(1-t)\le\delta$ gives $t\le\delta/(\delta+\norm H)$. Equality~minimizes $\sqrt{m/t}$ under this budget; no global optimality is claimed. The oblique extension in Remark~\ref{rem:balanced-oblique} applies with these weighted quantities.

We next show how \cref{thm:balanced} (as well as the direct $\R^N$ recurrence residual $F$) transfers small tridiagonal Ritz residuals $\zeta=\beta_j|e_j^T y|$ into spectral containment of $\theta$ and acute-angle alignment of computed physical Ritz vectors $x=Q(:,1:j)y$.

\begin{theorem}[Ritz containment and physical Ritz-vector accuracy]\label{thm:ritz-transfer}
Under~the hypotheses of \cref{thm:balanced}, fix any step $1\le j\le k$ and any unit eigenvector $T_j y = \theta y$ ($T_j=T_k(1:j,1:j)$, $\norm{y}=1$). Put $\zeta=\beta_j|e_j^T y|$ and $x=Q_j y=D_{\mathrm b}U_{\mathrm b}(:,1:j)y$. Then
\begin{equation}\label{eq:scalarcert}
  \dist(\theta,\spec A) \le \delta + \zeta, \qquad \lambda_1 - \delta \le \theta \le \lambda_N + \delta,
\end{equation}
and the physical residual satisfies both the lifted bound and the direct $\R^N$ bound
\begin{equation}\label{eq:balanced-res}
  \norm{(A-\theta I)x} \le \min\bigl\{\sqrt{k+1}\,\delta + \zeta,\; \norm{F(:,1:j)} + \zeta\bigr\}.
\end{equation}
Consequently, if $\nu:=\norm{x}>0$, $N\ge 2$, and $\gamma_i(\theta):=\min_{\ell\neq i}|\lambda_\ell-\theta|>0$, then
\begin{equation}\label{eq:balanced-angle}
  \sin\angle(x,v_i) \le \frac{\min\bigl\{\sqrt{k+1}\,\delta + \zeta,\; \norm{F(:,1:j)} + \zeta\bigr\}}{\nu\,\gamma_i(\theta)} \le \frac{\kappa_{\mathrm b}\delta + \zeta}{\nu\,\gamma_i(\theta)}.
\end{equation}
\end{theorem}
\begin{proof}
Set $\psi=U_{\mathrm b}(:,1:j)y=\col(U(:,1:j)y,0)$. Orthonormality of $U_{\mathrm b}$ gives $\norm{\psi}=1$, $\psi^T B_{\mathrm b}\psi=y^T T_j y=\theta\in[\lambda_1-\delta,\lambda_N+\delta]$, and $(B_{\mathrm b}-\theta I)\psi=\beta_j(e_j^T y)U_{\mathrm b}(:,j+1)$. Hence $\norm{(B_{\mathrm b}-\theta I)\psi}=\zeta$, forcing $\dist(\theta,\spec B_{\mathrm b})\le\zeta$, and $\spec(B_{\mathrm b})\subseteq\Lambda_\delta$ yields \cref{eq:scalarcert}.

Next, $x=D_{\mathrm b}\psi$ and $D_{\mathrm b}U_{\mathrm b}(:,j+1)=q_{j+1}$ ($\norm{q_{j+1}}=1$) give
\[
  (A-\theta I)x = (AD_{\mathrm b} - D_{\mathrm b}B_{\mathrm b})\psi + D_{\mathrm b}(B_{\mathrm b}-\theta I)\psi = (AD_{\mathrm b} - D_{\mathrm b}B_{\mathrm b})\psi + \beta_j(e_j^T y)q_{j+1}.
\]
Because the bottom $N$-block of $\psi$ vanishes and $D_{\mathrm b}=[D_{\mathrm{sum}}\ \ \sqrt{m}\,I_N]$ with $\norm{D_{\mathrm{sum}}}=\sqrt{m}=\sqrt{k+1}$, the vector $(AD_{\mathrm b}-D_{\mathrm b}B_{\mathrm b})\psi$ equals $-D_{\mathrm{sum}}\Delta U(:,1:j)y$, whose norm is at most $\sqrt{k+1}\norm{\Delta}\le\sqrt{k+1}\,\delta$. On~the other hand, multiplying $AQ_j=Q_jT_j+\beta_j q_{j+1}e_j^T+F(:,1:j)$ by $y$ gives $(A-\theta I)x=\beta_j(e_j^T y)q_{j+1}+F(:,1:j)y$, of norm at most $\zeta+\norm{F(:,1:j)}$. Combining both estimates proves \cref{eq:balanced-res}. \mbox{Finally,}~setting $z=x/\nu$ yields the spectral lower bound
\[
  \norm{(A-\theta I)z}^2 = \sum_{\ell=1}^N|\lambda_\ell-\theta|^2|v_\ell^T z|^2 \ge \gamma_i(\theta)^2\norm{(I-\Pi_i)z}^2,
\]
which establishes the angle bound \cref{eq:balanced-angle}.
\end{proof}

For the raw columns, put $\widehat x=\widehat Q(:,1:j)y$. The recorded recurrence gives
\begin{equation}\label{eq:raw-ritz}
 (A-\theta I)\widehat x=\widehat F(:,1:j)y+\beta_j(e_j^Ty)\widehat q_{j+1},\qquad
 \sin\angle(\widehat x,v_i)\le
 \frac{\norm{\widehat F(:,1:j)y}+\zeta d_{j+1}}{\norm{\widehat x}\,\gamma_i(\theta)}
\end{equation}
when $\widehat x\ne0$ and $\gamma_i(\theta)>0$. The same spectral expansion proves this bound; the finite balanced lift recovers $Q$, whereas \cref{thm:plato} also recovers $\widehat Q$ exactly.

\begin{corollary}[Collinearity of ghost Ritz vectors]\label{cor:overlap}
If two normalized physical Ritz vectors $z_1,z_2\in\R^N$ associated with Ritz values near $\lambda_i$ satisfy $\sin\angle(z_r,v_i)=\norm{(I-\Pi_i)z_r}\le t_r<1$ ($r=1,2$), then
\begin{equation}\label{eq:overlap}
  |z_1^T z_2| \ge \sqrt{1-t_1^2}\sqrt{1-t_2^2} - t_1 t_2,
\end{equation}
and in particular $|z_1^T z_2|\ge 1-2t^2$ whenever $t_1,t_2\le t$.
\end{corollary}
\begin{proof}
Write $z_r=a_r v_i + h_r$ with $h_r\perp v_i$, $\norm{h_r}\le t_r<1$, and $|a_r|=\sqrt{1-\norm{h_r}^2}$, which is at least $\sqrt{1-t_r^2}$. Applying Cauchy--Schwarz and the reverse triangle inequality to $z_1^T z_2 = a_1 a_2 + h_1^T h_2$ yields \cref{eq:overlap}.
\end{proof}

Notice in \cref{eq:scalarcert} that $\spec(B_{\mathrm b})\subseteq\Lambda_\delta$ alone does not confine unconverged Ritz values to $\Lambda_\delta$ (for instance, $B=\diag(1,3)$ with $b=(1,1)^T/\sqrt{2}$ has $T_1=[2]\notin\{1,3\}$); the residual term $\zeta=\beta_j|e_j^T y|$ is essential. Likewise, in \cref{eq:balanced-angle}, $\nu=\norm{Q(:,1:j)y}$ is directly observable from the stored vectors: whenever two ghost eigenvectors of $T_j$ have small $\zeta$ near an isolated eigenvalue $\lambda_i$ and nondegenerate norms $\nu$, with $\min\{\sqrt{k+1}\,\delta,\norm{F(:,1:j)}\}+\zeta$ small relative to $\nu\gamma_i(\theta)$ for each pair, \cref{thm:ritz-transfer,cor:overlap} guarantee that their physical shadows nearly align with $\pm v_i$, whereas unconverged members of a cluster with larger $\zeta$ need not yet align.

\section{Pure Plato's cave: universal scalar zero-leak realization}\label{sec:plato}
While \cref{thm:balanced} constructs a run-dependent finite matrix $B_{\mathrm b}$ with small cross-band leakage, one may ask whether \emph{one fixed self-adjoint operator}, independent of the run $s\in\mathcal{S}$, can realize every admissible $k$-step trajectory with \emph{exact} zero-leak band-to-eigenspace projections ($D_s E_i=\Pi_i D_s$) and exact recovery of the \emph{raw} stored vectors $\widehat Q_s$. Note~first what cannot remain fixed across distinct runs: because exact Lanczos from $(\Acal_*,b)$ is uniquely determined by $\alpha_1=\ip{b}{\Acal_* b}$, $\beta_1=\norm{\Acal_* b-\alpha_1 b}$, and three-term orthogonalization independently of $D_s$, varying $T_k^{(s)}$ across $s\in\mathcal{S}$ requires the lifted starting state $b_s$ to depend on $s$. The shadow map $D_s$ may also depend on $s$. \mbox{Remarkably,}~the Hilbert space $\Hh_*$, self-adjoint operator $\Acal_*$, inner product, and spectral band projections $E_1,\dots,E_N$ can all be fixed \emph{once and for all} with uniform multiplicity one.

\begin{theorem}[Plato's Cave Theorem: universal scalar zero-leak realization]\label{thm:plato}
Let~$A=A^T\in\R^{N\times N}$ have simple eigenvalues $\lambda_1<\dots<\lambda_N$, orthonormal eigenvectors $v_i$, and $\Pi_i=v_i v_i^T$. Let $\mathcal{S}$ index any collection of nonterminated $k$-step runs with recorded coefficients $(\alpha_j^{(s)},\beta_j^{(s)})_{j=1}^k$ ($\beta_j^{(s)}>0$), target matrices $V_s\in\R^{N\times m}$ (in particular the raw stored vectors $V_s=\widehat Q_s$), and admissible spectral certificates $\delta_s$ (\cref{def:certificate}). Fix $\delta_*\ge 0$ and $r$ such that (omitting $r<g/2$ when $N=1$)
\begin{equation}\label{eq:uniform-bands}
  \delta_s \le \delta_* < r < \frac{g}{2} \quad (s\in\mathcal{S}), \qquad I_i = [\lambda_i-r,\lambda_i+r], \qquad \Lambda = \bigcup_{i=1}^N I_i.
\end{equation}
Define, independently of $s\in\mathcal{S}$, the scalar Lebesgue space and multiplication operator
\begin{equation}\label{eq:fixed-operator}
  \Hh_* := L^2(\Lambda,dt), \qquad (\Acal_* f)(t) := t f(t), \qquad E_i f := \mathbf{1}_{I_i} f \quad (1\le i\le N).
\end{equation}
Then $\Acal_*$ is bounded and self-adjoint on $\Hh_*$, has purely absolutely continuous spectrum $\spec(\Acal_*)=\Lambda$ of uniform spectral multiplicity one (minimal among all self-adjoint operators with spectrum $\Lambda$), and satisfies $\norm{\Acal_*}=\norm{A}+r$.

Moreover, for every run $s\in\mathcal{S}$ there exist a unit vector $b_s\in\Hh_*$, an exact orthonormal Lanczos sequence $\phi_1^{(s)},\dots,\phi_m^{(s)}$ ($\phi_1^{(s)}=b_s$) on $\Acal_*$ reproducing $(\alpha_j^{(s)},\beta_j^{(s)})_{j=1}^k$, isometries $J_s,L_s:\R^N\to\Hh_*$, a scalar $c_s\in(0,1/\sqrt{5}]$, and a bounded observation $D_s=J_s^*/c_s:\Hh_*\to\R^N$ with $D_s L_s=I_N$ and rank-$N$ oblique projection $P_s=L_s D_s$ ($P_s^2=P_s$, $\norm{P_s}=\norm{D_s}=1/c_s$) satisfying, for all $1\le j\le m$ and $1\le i\le N$,
\begin{align}
  J_s^*\phi_j^{(s)} &= c_s V_s(:,j), & D_s\phi_j^{(s)} &= V_s(:,j), & P_s\phi_j^{(s)} &= L_s V_s(:,j), \label{eq:universal-observe}\\
  J_s^*\Acal_* J_s &= A, & L_s^*\Acal_* L_s &= A, & D_s\Acal_* L_s &= A, \label{eq:universal-compress}\\
  E_i J_s &= J_s\Pi_i, & E_i L_s &= L_s\Pi_i, & D_s E_i &= \Pi_i D_s, \label{eq:universal-band}\\
  P_s E_i &= E_i P_s, & P_s(E_i\Hh_*) &= L_s\ran\Pi_i, & J_s J_s^*(E_i\Hh_*) &= J_s\ran\Pi_i. \label{eq:universal-project}
\end{align}
Explicitly, if $w_s>0$ is a representing density from \cref{prop:moments-known} with orthonormal polynomials $p^{(s)}=(p_0^{(s)},\dots,p_k^{(s)})^T$, $G_{i,s}=\int_{I_i}p^{(s)}(t)p^{(s)}(t)^T w_s(t)\,dt\succ 0$, and $H_{i,s}=(V_s^T v_i)^T G_{i,s}^{-1}(V_s^T v_i)$, then $c_s=1/\sqrt{5\max(1,H_{1,s},\dots,H_{N,s})}$ is admissible.
\end{theorem}
\begin{proof}
Multiplication by $t$ on $\Hh_*=L^2(\Lambda,dt)$ is bounded and self-adjoint with norm $\max_{t\in\Lambda}|t|=\norm{A}+r$, spectral projections $E_i=\mathbf{1}_{I_i}(\Acal_*)$, and purely absolutely continuous spectrum $\Lambda$ of uniform multiplicity one \cite[Theorems~3.1 and 3.18, eqs.~(3.62)--(3.64) and intervening text]{Teschl2009}.

Fix $s\in\mathcal{S}$ and suppress $s$ in intermediate notation. Since $\delta<r$, \cref{prop:moments-known} yields a bounded probability density $w>0$ on $\Lambda$ whose orthonormal polynomials $p_0,\dots,p_k$ ($p_0\equiv 1$) satisfy the three-term recurrence with coefficients $(\alpha_j,\beta_j)_{j=1}^k$. Set
\begin{equation}\label{eq:universal-start}
  b(t) := \sqrt{w(t)}, \qquad \phi_j(t) := p_{j-1}(t)\sqrt{w(t)} \qquad (1\le j\le m).
\end{equation}
Then $\ip{\phi_j}{\phi_\ell}_{\Hh_*}=\int_\Lambda p_{j-1}(t)p_{\ell-1}(t)w(t)\,dt=\delta_{j\ell}$, and multiplication by $t$ on $\Hh_*$ starting from $b=\phi_1$ generates $\phi_1,\dots,\phi_m$ with the exact coefficients $(\alpha_j,\beta_j)_{j=1}^k$.

Because $I_1,\dots,I_N$ are pairwise disjoint ($r<g/2$), the subspaces $E_i\Hh_*=L^2(I_i,dt)$ are mutually orthogonal and reduce $\Acal_*$. On each band $I_i$, $G_i=\int_{I_i}p(t)p(t)^T w(t)\,dt$ is symmetric positive definite because $w>0$ on the nondegenerate interval $I_i$. Putting $z_i=V^T v_i\in\R^m$, $H_i=z_i^T G_i^{-1}z_i$, and $c=1/\sqrt{5\max(1,H_1,\dots,H_N)}\in(0,1/\sqrt{5}]$, the minimum-norm bandwise interpolant \cite[Theorem~21 and eqs.~(16)--(18)]{WangXu2021}
\[
  h_i^0(t) := c\,\mathbf{1}_{I_i}(t)\sqrt{w(t)}\,p(t)^T G_i^{-1}z_i \in E_i\Hh_*
\]
satisfies $\ip{h_i^0}{\phi_j}_{\Hh_*}=c\,z_i^T G_i^{-1}\int_{I_i}p(t)p_{j-1}(t)w(t)\,dt = c\,v_i^T V(:,j)$ for $1\le j\le m$, $\sigma_i:=\norm{h_i^0}_{\Hh_*}^2=c^2 H_i\le 1/5$, and $d_i:=\ip{h_i^0}{(\Acal_*-\lambda_i I)h_i^0}_{\Hh_*}$ satisfies $|d_i|\le r\sigma_i$. Applying \cref{lem:subinterval} (proved in Appendix~\ref{app:technical}) on each band $I_i$ yields orthogonal unit functions $h_i,u_i\in E_i\Hh_*$ such that $\ip{h_i}{\phi_j}_{\Hh_*}=c\,v_i^T V(:,j)$, $\ip{u_i}{\phi_j}_{\Hh_*}=0$ ($1\le j\le m$), $\ip{h_i}{\Acal_* h_i}_{\Hh_*}=\ip{u_i}{\Acal_* u_i}_{\Hh_*}=\lambda_i$, and $\ip{h_i}{\Acal_* u_i}_{\Hh_*}=0$.

Define $J,W:\R^N\to\Hh_*$ by $Jv_i=h_i$ and $Wv_i=u_i$ ($1\le i\le N$). \mbox{Mutual}~orthogonality of $E_1\Hh_*,\dots,E_N\Hh_*$ implies $J^*J=W^*W=I_N$, $J^*W=0$, $E_i J=J\Pi_i$, $E_i W=W\Pi_i$, $J^*\Acal_* J=W^*\Acal_* W=\sum_{i=1}^N\lambda_i\Pi_i=A$, $J^*\Acal_* W=0$, $J^*\phi_j=cV(:,j)$, and $W^*\phi_j=0$. Setting $D=J^*/c$, $L=cJ+\sqrt{1-c^2}\,W$, and $P=LD$ gives $L^*L=c^2 I_N+(1-c^2)I_N=I_N$, $DL=I_N$, $P^2=P$, $\norm{P}=\norm{D}=1/c$ (since $L$ is isometric and $c<1$), $L^*\Acal_* L=c^2 A+(1-c^2)A=A$, $D\Acal_* L=J^*\Acal_* J+(\sqrt{1-c^2}/c)J^*\Acal_* W=A$, and all band-intertwining identities \cref{eq:universal-observe,eq:universal-compress,eq:universal-band,eq:universal-project}.
\end{proof}

\begin{corollary}[Intertwining residuals and zero-leak Ritz shadows]\label{cor:plato-props}
In \cref{thm:plato} with $V_s=\widehat Q_s$, each run $s\in\mathcal{S}$ satisfies $\norm{\Acal_* J_s - J_s A}\le r$, $\norm{\Acal_* L_s - L_s A}\le r$, $\norm{D_s\Acal_* - A D_s}\le r/c_s$, and $(A D_s - D_s\Acal_*)\phi_j^{(s)}=\widehat f_j^{(s)}$ for $1\le j\le k$. \mbox{Furthermore,}~every $z\in E_i\Hh_*$ with $D_s z\neq 0$ satisfies $D_s z\in\operatorname{span}\{v_i\}$, while any lifted Ritz vector $\psi=\sum_{\ell=1}^j y_\ell\phi_\ell^{(s)}$ with $T_j^{(s)}y=\theta y$, $\norm{y}=1$, $\zeta=\beta_j^{(s)}|e_j^T y|$, $N\ge 2$, $s_i(\theta):=\dist(\theta,\Lambda\setminus I_i)>0$, and $D_s\psi\neq 0$ obeys
\begin{equation}\label{eq:samemodellocal}
  \norm{(I-E_i)\psi} \le \frac{\zeta}{s_i(\theta)}, \qquad \sin\angle(D_s\psi,v_i) \le \frac{\zeta}{c_s\,s_i(\theta)\norm{D_s\psi}}.
\end{equation}
\end{corollary}
\begin{proof}
Since $(\Acal_*-\lambda_i I)J_s v_i\in E_i\Hh_*$ has norm at most $r$ on orthogonal band subspaces, expanding any $x\in\R^N$ in $\{v_i\}$ gives $\norm{\Acal_* J_s - J_s A}\le r$ and $\norm{\Acal_* L_s - L_s A}\le r$; taking adjoints and dividing by $c_s$ yields $\norm{D_s\Acal_* - A D_s}\le r/c_s$. Applying $D_s$ to $\Acal_*\phi_j^{(s)}=\beta_{j-1}^{(s)}\phi_{j-1}^{(s)}+\alpha_j^{(s)}\phi_j^{(s)}+\beta_j^{(s)}\phi_{j+1}^{(s)}$ and subtracting from $A\widehat q_j^{(s)}=\beta_{j-1}^{(s)}\widehat q_{j-1}^{(s)}+\alpha_j^{(s)}\widehat q_j^{(s)}+\beta_j^{(s)}\widehat q_{j+1}^{(s)}+\widehat f_j^{(s)}$ gives $(A D_s - D_s\Acal_*)\phi_j^{(s)}=\widehat f_j^{(s)}$. \mbox{Finally,}~$\norm{(\Acal_*-\theta I)\psi}=\zeta$ gives $\norm{(I-E_i)\psi}\le\zeta/s_i(\theta)$ by spectral integration outside $I_i$, and $(I-\Pi_i)D_s\psi=D_s(I-E_i)\psi$ with $\norm{D_s}=1/c_s$ yields \cref{eq:samemodellocal}.
\end{proof}

For $D_s\psi\ne0$ and $s_i(\theta)>0$, \cref{eq:samemodellocal} bounds the physical sine by $\zeta/(c_s s_i(\theta)\norm{D_s\psi})$. A~sufficiently small residual can therefore give accuracy even when $1/c_s$ is large, whereas an uncontrolled factor $1/c_s=\norm{D_s}$ renders the bound vacuous.

\begin{remark}[Simultaneous constraints, undetermined directions, and $\sqrt{5}$ density-optimality]\label{rem:plato-optimality}
Simply prescribing a bounded linear map on $m$ orthonormal vectors in an infinite-dimensional Hilbert space is elementary. What gives \cref{thm:plato} mathematical content is satisfying all structural constraints simultaneously on one fixed scalar multiplication operator $\Acal_*$: exact $k$-step Lanczos dynamics, exact band-to-eigenspace intertwining $D_s E_i=\Pi_i D_s$, an isometric right inverse $D_s L_s=I_N$ (with $D_s=J_s^*/c_s$), and exact compressions to $A$ (\cref{eq:universal-compress}). At the same time, because \cref{thm:plato} permits an arbitrary target matrix $V_s\in\R^{N\times m}$ for the same recorded scalar recurrence by varying $D_s$, the universal realization is compatible with arbitrary physical Ritz angles and cannot by itself explain physical ghost alignment without an independent bound on $\norm{D_s}$ (\cref{sec:balanced}) or on the physical residual $F_{V_s}$.

Moreover, for a fixed target $V\in\R^{N\times m}$ and representing density $w>0$ on $\Lambda$ with $G_i$ and $H_i=(V^T v_i)^T G_i^{-1}(V^T v_i)$ as in \cref{thm:plato}, set $M:=\max\{1,\max_{1\le i\le N}\sqrt{H_i}\}$. Let~$\kappa_*$ be the infimum of $\norm{D}$ over realizations satisfying the conclusions of \cref{thm:plato} for $(w,V)$---or even over any exact self-adjoint realization $(\Hh,\Acal,b)$ with starting spectral measure $w(t)\,dt$ satisfying only $D\phi_j=V(:,j)$, $v_i^T D=v_i^T D E_i$, and $DL=I_N$ for an isometry $L$. Then
\begin{equation}\label{eq:sqrt5-opt}
  M \le \kappa_* \le \sqrt{5}\,M.
\end{equation}
Indeed, $DL=I_N$ forces $1=\norm{DL}\le\norm{D}$, while for each $i$ with $H_i>0$, $\ell_i:=D^* v_i=E_i D^* v_i$ satisfies $\ip{\ell_i}{E_i\phi_j}=(V^T v_i)_j$ where $\{E_i\phi_j\}_{j=1}^m$ has Gram matrix $G_i$; Cauchy--Schwarz against $\psi_i:=\sum_{j=1}^m(G_i^{-1}V^T v_i)_j E_i\phi_j$ ($\norm{\psi_i}=\sqrt{H_i}$, $\ip{\ell_i}{\psi_i}=H_i$) gives $\norm{D}\ge\norm{\ell_i}\ge\sqrt{H_i}$. The upper bound $\sqrt{5}\,M$ is attained by \cref{thm:plato}, so for a fixed density our construction is within $\sqrt{5}$ of the least possible zero-leak observation norm.
\end{remark}

\section{Zero-leak obstruction, leakage relaxation, and point-spectrum invariance}\label{sec:obstruction}
By Remark~\ref{rem:plato-optimality}, the four-subinterval completion of \cref{thm:plato} loses at most a factor of $\sqrt{5}$ for a fixed representing density $w_s$, where $H_{i,s}$ inverts the bandwise polynomial Gram matrix $G_{i,s}=\int_{I_i}p^{(s)}(t)p^{(s)}(t)^T w_s(t)\,dt$ over an interval of tiny length $2r$. One might still ask whether varying the density $w_s$, the Hilbert space $\Hh$, or the self-adjoint operator $\Acal$ could keep $\norm{D}$ moderate while maintaining strict band isolation $DE_i=\Pi_i D$. Paired with \cref{thm:plato}, our next theorem proves that the obstruction is completely model-independent: while the ideal cave operator can project onto any synthetic target $V_s$ at zero leakage, projecting onto the columns of an actual inexact Lanczos run with nonzero polynomial defects can be extraordinarily expensive.

\begin{theorem}[Polynomial and multi-band Chebyshev zero-leak obstruction]\label{thm:obstruction}
Let $\Acal=\Acal^*$ be bounded on $\Hh$, let $r>0$ and $I_i=[\lambda_i-r,\lambda_i+r]$, let $p_0,\ldots,p_k$ be the recurrence polynomials of exact Lanczos on $\Acal$ from unit $b=\phi_1$, producing orthonormal $\phi_j=p_{j-1}(\Acal)b$ ($1\le j\le m$) with recorded coefficients $(\alpha_j,\beta_j)_{j=1}^k$, let $E_i=\mathbf{1}_{I_i}(\Acal)$, and let $D:\Hh\to\R^N$ be bounded with $D\phi_j=V(:,j)$ and $\kappa:=\norm{D}$.
\begin{enumerate}
\item \emph{(Single-band monomial and Chebyshev bounds.)} Fix $i\in\{1,\dots,N\}$ satisfying $v_i^T D = v_i^T D E_i$. For every polynomial $h(t)=\sum_{j=1}^m z_j p_{j-1}(t)$ ($z\in\R^m$),
\begin{equation}\label{eq:poly-obs}
  |v_i^T V z| \le \kappa\norm{E_i b}\max_{t\in I_i}|h(t)| \le \kappa\max_{t\in I_i}|h(t)|.
\end{equation}
In particular, setting $z_{i,d}:=((Z_m-\lambda_i I_m)/a)^d e_1$ and $\ell_{i,d}:=v_i^T V z_{i,d}$ ($1\le d\le k$), one has $\kappa\ge |\ell_{i,d}|(a/r)^d$. For any test radius $r_0\ge r$, define $t_{i,0}(r_0)=e_1$, $t_{i,1}(r_0)=r_0^{-1}(Z_m-\lambda_i I_m)e_1$,
\[
  t_{i,d}(r_0) = 2r_0^{-1}(Z_m-\lambda_i I_m)t_{i,d-1}(r_0) - t_{i,d-2}(r_0) \qquad (2\le d\le k),
\]
and $\tau_{i,d}(r_0):=v_i^T V t_{i,d}(r_0)$; then $\kappa\ge\max_{0\le d\le k}|\tau_{i,d}(r_0)|$.
\item \emph{(Multi-band $\ell^2$ Chebyshev bound.)} If $DE_i=\Pi_i D$ for all $1\le i\le N$ and $I_1,\dots,I_N$ are pairwise disjoint, then
\begin{equation}\label{eq:chebyshev-multiband}
  \kappa \ge \left(\sum_{i=1}^N \max_{0\le d\le k}|\tau_{i,d}(r)|^2\right)^{1/2}.
\end{equation}
\end{enumerate}
The same lower bounds hold for $\norm{P}$ when $P=LD$ ($L^*L=I_N$) and for $1/c$ when $J^*\phi_j=cV(:,j)$ ($J^*J=I_N$, $J^*E_i=\Pi_i J^*$).
\end{theorem}
\begin{proof}
Since $\phi_j=p_{j-1}(\Acal)b$, linearity gives $Dh(\Acal)b=Vz$. When $v_i^T D=v_i^T D E_i$, spectral calculus on $I_i$ \cite[Theorem~3.1, eqs.~(3.18)--(3.19)]{Teschl2009} yields
\[
  |v_i^T V z| = |v_i^T D E_i h(\Acal)b| \le \kappa\norm{h(\Acal)E_i b} \le \kappa\max_{t\in I_i}|h(t)|\,\norm{E_i b},
\]
proving \cref{eq:poly-obs}. Because $d\le k$ multiplications by $Z_m$ starting from $e_1$ never access entry $(m,m)$ or leave coordinates $1,\dots,m$, action of $Z_m$ on $e_1$ matches multiplication by $t$ in the basis $\{p_{j-1}\}_{j=1}^m$ up to degree $k$. Choosing $h(t)=((t-\lambda_i)/a)^d$ ($\max_{I_i}|h|=(r/a)^d$) gives $\kappa\ge|\ell_{i,d}|(a/r)^d$, while using $T_d(\cos t)=\cos(dt)$ to define the Chebyshev polynomial and choosing $h(t)=T_d((t-\lambda_i)/r_0)$ for $r_0\ge r$ ($\max_{I_i}|h|\le 1$ \cite[eq.~(18.5.1)]{DLMF}) gives $z=t_{i,d}(r_0)$ and $|\tau_{i,d}(r_0)|\le\kappa\norm{E_i b}\le\kappa$. When~$I_1,\dots,I_N$ are disjoint, $E_1,\dots,E_N$ are mutually orthogonal projections; picking $d_i$ maximizing $|\tau_{i,d}(r)|$ in each band and summing $|\tau_{i,d_i}(r)|^2\le\kappa^2\norm{E_i b}^2$ over $i$ gives $\sum_{i=1}^N|\tau_{i,d_i}(r)|^2\le\kappa^2\sum_{i=1}^N\norm{E_i b}^2\le\kappa^2\norm{b}^2=\kappa^2$, proving \cref{eq:chebyshev-multiband}.
\end{proof}

Even for $k=2$, \cref{prop:twostep} in Appendix~\ref{app:technical} exhibits an admissible perturbed trajectory of local error $\tau a$ for which $\kappa r^2\ge |2\tau-r^2|$, ruling out simultaneously $r\le M\tau a$ for fixed $M>0$ and bounded $\kappa$ as $\tau\to 0$. Our next theorem reveals the exact local-error mechanism behind $\ell_{i,d}$ and establishes precisely what changes when cross-band leakage is allowed or when infinite-dimensional self-adjoint point eigenspaces are added.

\begin{theorem}[Local-error identity, incoming leakage, and point-spectrum invariance]\label{thm:leak-point}
Let $A\in\R^{N\times N}$ and $V\in\R^{N\times m}$, $F_V=AV_k-V\Tb$, $Z_m$, $z_{i,d}$, and $\ell_{i,d}=v_i^T V z_{i,d}$ be as in \cref{sec:prelim,thm:obstruction} with $\beta_1,\dots,\beta_k>0$, and put $w_{i,d-1}:=((Z_m-\lambda_i I_m)/a)^{d-1}e_1$ ($1\le d\le k$).
\begin{enumerate}
\item \emph{(Exact local-error defect identity.)} For all $1\le i\le N$ and $1\le d\le k$, the $m$th coordinate $(w_{i,d-1})_m$ vanishes and
\begin{equation}\label{eq:ell-from-F}
  \ell_{i,d} = -\frac{1}{a}\,v_i^T F_V\,(w_{i,d-1})_{1:k}.
\end{equation}
Thus $\ell_{i,d}$ vanishes identically when $F_V=0$ and is strictly an \emph{a posteriori} functional of $F_V$: upper bounds on $\norm{F_V}$ alone cannot prevent cancellation or force $|\ell_{i,d}|>0$ \emph{a priori}.
\item \emph{(Quantitative incoming-leakage relaxation.)} In the setting of \cref{thm:obstruction} \emph{without} assuming $v_i^T D=v_i^T DE_i$, put $\eps_i:=\norm{v_i^T D(I-E_i)}$ and $\kappa:=\norm{D}$. For every polynomial $h(t)=\sum_{j=1}^m c_j p_{j-1}(t)$ ($c\in\R^m$) and in particular for $c=z_{i,d}$,
\begin{equation}\label{eq:monomial-leak}
  |v_i^T V c| \le \kappa\max_{t\in I_i}|h(t)| + \eps_i\norm{c}_2, \qquad |\ell_{i,d}| \le \kappa\left(\frac{r}{a}\right)^d + \eps_i\norm{z_{i,d}}_2.
\end{equation}
\item \emph{(Infinite-multiplicity point spectra.)} \mbox{\Cref{thm:obstruction}}~holds for every bounded self-adjoint $\Acal$, including arbitrary finite- or infinite-dimensional point eigenspaces $\mathcal{V}_i:=\ker(\Acal-\lambda_i I)$. Writing $P_{\mathcal{V}_i}$ for the orthogonal projection onto $\mathcal{V}_i$, $v_i^T D=v_i^T DE_i$ implies the tightened bound $|\ell_{i,d}|\le\kappa(r/a)^d\sqrt{\norm{E_i b}^2-\norm{P_{\mathcal{V}_i}b}^2}$ ($1\le d\le k$). In particular, if $\spec(\Acal)\subseteq\{\lambda_1,\dots,\lambda_N\}$ ($r=0$, even with $\dim\mathcal{V}_i=\infty$), exact Lanczos terminates in at most $N$ steps and forces $\ell_{i,d}=0$ ($1\le d\le k$) under $v_i^T D=v_i^T DE_i$.
\end{enumerate}
\end{theorem}
\begin{proof}
(1) Because $d-1\le k-1$ steps of tridiagonal $Z_m$ from $e_1$ reach at most index $d\le k<m$, $(w_{i,d-1})_m=0$. Put $u=(w_{i,d-1})_{1:k}\in\R^k$. Thus $(Z_m-\lambda_i I_m)w_{i,d-1}$ equals $\Tb u-\lambda_i\col(u,0)$, so left-multiplying by $V$ and using $V\Tb=AV_k-F_V$ yields
\[
  a\,V z_{i,d} = V(Z_m-\lambda_i I_m)w_{i,d-1} = (V\Tb - \lambda_i V_k)u = (A-\lambda_i I)V_k u - F_V u.
\]
Left-multiplying by $v_i^T$ and using $v_i^T(A-\lambda_i I)=0$ proves \cref{eq:ell-from-F}.

(2) Split $v_i^T V c = v_i^T D E_i h(\Acal)b + v_i^T D(I-E_i)h(\Acal)b$. The first term has magnitude at most $\kappa\norm{E_i b}\max_{I_i}|h|\le\kappa\max_{I_i}|h|$; the second has magnitude at most $\eps_i\norm{(I-E_i)h(\Acal)b}\le\eps_i\norm{h(\Acal)b}=\eps_i\norm{c}_2$ since $\phi_1,\dots,\phi_m$ are orthonormal. \mbox{Specializing}~to $c=z_{i,d}$ gives \cref{eq:monomial-leak}.

(3) Spectral-calculus bounds $\norm{h(\Acal)E_i}\le\sup_{t\in I_i}|h(t)|$ hold for every bounded self-adjoint $\Acal$ regardless of spectral multiplicity or measure type. Because $\mathcal{V}_i:=\ker(\Acal-\lambda_i I)$ lies in $\ran E_i$, reduces $\Acal$, and satisfies $(\Acal-\lambda_i I)|_{\mathcal{V}_i}=0$, the vector $E_i(\Acal-\lambda_i I)^d b$ equals $(\Acal-\lambda_i I)^d(E_i-P_{\mathcal{V}_i})b$, of norm at most $r^d\sqrt{\norm{E_i b}^2-\norm{P_{\mathcal{V}_i}b}^2}$ for $d\ge 1$. When $r=0$, $I=\sum_{i=1}^N P_{\mathcal{V}_i}$, so $\operatorname{span}\{\Acal^\ell b:\ell\ge 0\}$ lies inside $\operatorname{span}\{P_{\mathcal{V}_1}b,\dots,P_{\mathcal{V}_N}b\}$ of dimension at most $N$, forcing $(\Acal-\lambda_i I)^d E_i b=0$.
\end{proof}

If purely absolutely continuous self-adjoint spectrum is required, \cref{prop:continuous-balanced} in Appendix~\ref{app:technical} builds a leaky model at radius $r=\delta+\eta$, $\eta>0$, with $M_V=\max(1,\norm V)$ and an oblique projection $P_{\mathrm{ac}}$ of norm $\norm{P_{\mathrm{ac}}}=2(2a+r+\eta)M_V/\eta$, independent of the moment-inversion factor $(a/r)^k$. When $r<g/2$, its incoming observed leakage is at most $2(2a+r+\eta)M_V/(g_i-r)$, which need not vanish with $\eta$.

\section{Numerical experiments}\label{sec:experiments}
We illustrate the theoretical results on reproducible floating-point trajectories, separating binary64/long-double diagnostics from 50- and 100-digit outward interval enclosures and exact rational (\texttt{Fraction}) certificates.

\subsection{24-step binary32 benchmark: ghosts, zero-leak blowup, and controlled leakage}\label{sec:exp-hist}
Run unreorthogonalized IEEE binary32 Lanczos (unit round-off $u=2^{-24}$, about $5.96\times 10^{-8}$) for $k=24$ steps on the diagonal matrix $A\in\R^{12\times 12}$ with eigenvalues $1,2,3,4,5,7,10,15,20,35,50,100$ ($a=100$, minimum gap $g=1$) from a binary32-normalized random vector (NumPy seed $20261116$). The Gram and local-error diagnostics use normalized $Q$; the physical Ritz vectors reported below use raw $\widehat Q$. Global orthogonality fails completely ($\norm{Q^T Q-I}=3.0000002$), while local residuals remain at round-off scale ($\max_j\norm{f_j}=7.00\times 10^{-6}$, $\max_j|\beta_j q_j^T q_{j+1}|=5.49\times 10^{-6}$). Multiple ghost Ritz values form near the upper eigenvalues; for example, near the simple eigenvalue $\lambda_{10}=35$, $T_{24}$ has two Ritz values $35.0000009633$ and $35.0000033328$ with observable raw-vector norms $1.0659$ and $0.9294$, normalized residuals $1.10\times 10^{-6}$ and $3.53\times 10^{-6}$, and physical overlap $|z_1^T z_2|=0.9999999999999991$ between their unit-normalized physical vectors $z_1,z_2$, although their tridiagonal and lifted Ritz vectors are orthogonal.

Importing the stored binary32 arrays as exact rationals and enclosing $\norm{E}_F$ in 50-digit outward interval arithmetic certifies $\norm{E}_F<3.66\times 10^{-5}$ (with binary64 spectral norm $\norm{\Delta_{\mathrm{opt}}}=\norm{E}\approx 2.02\times 10^{-5}$, vs.\ $\norm{\Delta_0}\approx 2.19\times 10^{-5}$ for the zero-block matrix). Choosing $\delta=3.66\times 10^{-5}$ and $\eta=5\times 10^{-6}$, with $r=\delta+\eta$, yields $2r=8.32\times 10^{-5}<g=1$, certifying all universal scalar zero-leak identities of \cref{thm:plato} on $L^2(\Lambda,dt)$.

Write $\theta_1^{(j)}<\dots<\theta_j^{(j)}$ for the eigenvalues of $T_j$ ($1\le j\le 24$) and $T_{24}y^{(r)}=\theta_r y^{(r)}$ with Ritz values in increasing order and $\norm{y^{(r)}}=1$. Put $\zeta=\zeta_r:=\beta_{24}|e_{24}^T y^{(r)}|$, $\widehat x_r=\widehat Q_{24} y^{(r)}$, and $z_r=\widehat x_r/\norm{\widehat x_r}$. At step~10 the Gram defect has norm $0.99649$, yet the second Ritz value near 100 first enters its certified band at step~12. At step~24 the $0.01$-neighborhoods of $20,35,50,100$ contain $2,2,3,4$ Ritz values, respectively ($1,1,2,3$ extra copies). Their certified bands contain $2,2,2,3$. Among the six same-cluster pairs whose two lifted residuals are below $10^{-3}$, the largest mutual sine is $1.74002\times10^{-5}$, for indices 23 and 24 near 100.

\begin{figure}[tbp]
  \centering
  \includegraphics[width=0.98\textwidth]{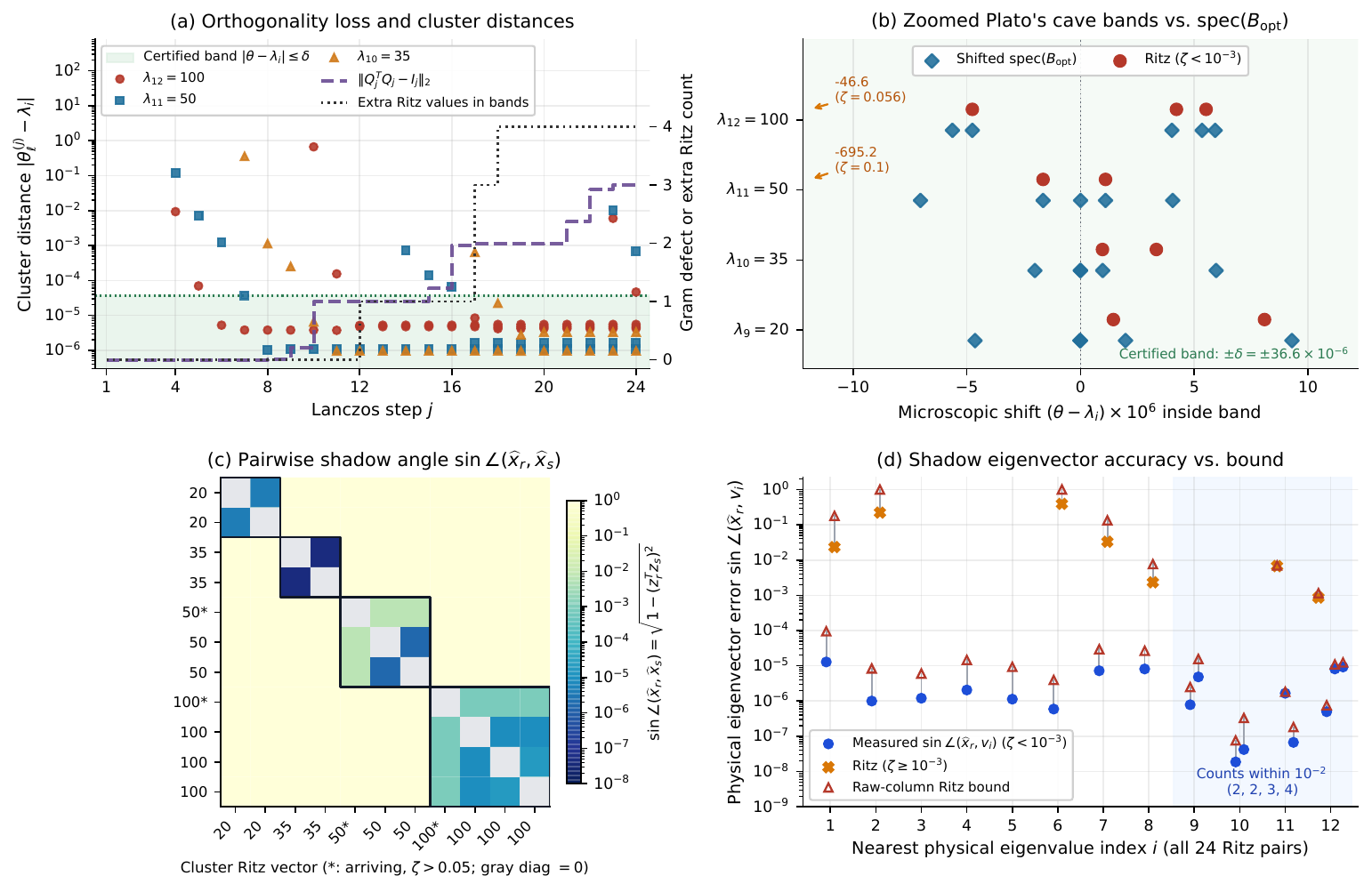}
  \caption{24-step binary32 Lanczos benchmark on $A=\diag(1,2,3,4,5,7,10,15,20,35,50,100)$. (a)~Cluster distances $|\theta_\ell^{(j)}-\lambda_i|$ to $35,50,100$ and Gram defect $\norm{Q_j^TQ_j-I_j}_2$. The step count sums the extra Ritz values beyond the first in each of these three bands of radius $\delta=3.66\times10^{-5}$. (b)~Shifts from $20,35,50,100$ in units of $10^{-6}$ for the lifted eigenvalues of $B_{\mathrm{opt}}$ and the Ritz values of $T_{24}$. Only lifted shifts exceeding $10^{-10}$ in absolute eigenvalue units are shown. The two off-scale Ritz shifts are annotated, and $\zeta<10^{-3}$ defines convergence. (c)~Mutual sines $\sin\angle(\widehat x_r,\widehat x_s)=\sqrt{1-(z_r^T z_s)^2}$ for the 11 raw physical Ritz vectors in the four neighborhoods. An asterisk marks $\zeta>0.05$ and gray marks the diagonal. (d)~Physical eigenvector errors for all 24 Ritz pairs and the raw-column bound \cref{eq:raw-ritz}.}
  \label{fig:ghosts}
\end{figure}

Evaluating \cref{thm:obstruction,thm:leak-point} in exact rational arithmetic on $V=\widehat Q$ certifies the following consequences:
\begin{enumerate}
\item \emph{Local-error identity and zero-leak blowup.} Across all $12\times 24=288$ pairs $(i,d)$, $\ell_{i,d}=-\frac{1}{a}v_i^T\widehat F(w_{i,d-1})_{1:24}$ holds identically as exact fractions, with $|\ell_{12,24}|$ between $1.0530\times 10^{-9}$ and $1.0531\times 10^{-9}$ ($\approx 0.0177u$). At $r=4.16\times 10^{-5}$, the monomial bound gives $\norm{P}>1.4595\times 10^{144}$, the single-band Chebyshev bound at $\lambda_{12}=100$ gives $|\tau_{12,24}(r)|>1.2243\times 10^{151}$, and the multi-band $\ell^2$ Chebyshev bound \cref{eq:chebyshev-multiband} grows rapidly with degree $d$ ($8.52\times 10^4$ at $d=2$; $8.99\times 10^{17}$ at $d=4$; $1.90\times 10^{44}$ at $d=8$; $5.55\times 10^{97}$ at $d=16$), proving strictly $\norm{P}=\norm{D}>1.5610\times 10^{151}$ at $d=24$. Conversely, demanding $\norm{D}\le 5$ forces $r>66.63$, destroying band disjointness.
\item \emph{Necessary incoming leakage at moderate observation norm.} Since $\norm{z_{12,24}}_2$ lies between $0.20108$ and $0.20109$, \cref{eq:monomial-leak} makes incoming cross-band leakage $\eps_{12}>5.2368\times10^{-9}$ necessary whenever $\norm D\le8$ at $r=4.16\times 10^{-5}$.
\end{enumerate}
For the normalized target $V=Q$, 100-digit outward interval arithmetic bounds the multi-band expression in \cref{eq:chebyshev-multiband} from below by $1.9627\times10^{151}$ at the same radius. For the balanced zero-block model on this $Q$, the same precision gives $(4/3)\norm{E^TE}_{\infty}<(3.0065\times10^{-5})^2$, using the maximum absolute row sum, so $\norm{\Delta_0}\le(2/\sqrt3)\norm E<\delta$. This model has $\norm{D_{\mathrm b}}=\sqrt{50}$, exact compression (measured defect below $10^{-14}$ in binary64), and by \cref{thm:balanced} has incoming leakage $\eps_i^{\mathrm b}\le\sqrt{50}\,\delta/(1-\delta)$, strictly below $2.589\times10^{-4}$.

\subsection{Constructive continuous example and multi-precision scaling}\label{sec:exp-sweep}
As~a two-step instance of \cref{thm:plato}, we construct an explicit piecewise-polynomial representing density $w>0$ and scalar functions $h_i,u_i\in L^2(\Lambda,dt)$ in exact rational arithmetic for a recorded $k=2$ binary32 run on $A=\diag(1/16,1/8,1/2,1)$ ($\delta<6.09\times 10^{-8}$, $r=1/50<g/2=1/32$). Rational integration verifies exact moment matching through degree $4$, strict positivity of $w$ and sub-interval weights, exact zero-leak band intertwining, and an attained observation norm $\norm{P}=\norm{D}=1431$.

To test precision and horizon scaling across diagonal and dense matrices, put $\lambda^{(0)}=(4N)^{-1}(1,2,\dots,N-2,2N,4N)$ ($g=a/(4N)$) and let $H_N$ be the unnormalized Sylvester--Hadamard matrix ($H_1=[1]$, $H_{2n}=\begin{bmatrix}H_n&H_n\\H_n&-H_n\end{bmatrix}$, $H_NH_N^T=NI_N$). \mbox{Compare}~diagonal $A_{\mathrm D}=a\diag(\lambda^{(0)})$ against dense $A_{\mathrm H}=(a/N)H_N\diag(\lambda^{(0)})H_N^T$, with $N\in\{8,16,32\}$, $k=2N$, significand bits $p\in\{11,24,53\}$, $a\in\{2^{-20},1,2^{20}\}$. Across~all 54 runs, every accepted duplicate pair has $|z_1^Tz_2|\ge0.9999984$. The sweep checks the angle bound from each measured physical residual divided by its physical-vector norm and spectral separation, and the resulting overlap bound in \cref{cor:overlap}. \mbox{Figure}~\ref{fig:ghosts}(d) also evaluates the two terms of \cref{eq:raw-ritz} for the historical run. Acceptance~requires nonzero physical-vector norms and both normalized physical residuals and nearest-eigenvalue distances at most $10^{-4}a$. For $N=8,p=24$ in both families, running an independent 100-digit fully reorthogonalized Lanczos solver on the interior completion $B=A_0+\Delta_d$ defined in Appendix~\ref{app:certificates}, with arithmetic epsilon $\varepsilon_{\mathrm{mp}}$ and padding $d=(1+\sqrt{\varepsilon_{\mathrm{mp}}})\norm E$, reproduces the recorded $\alpha_j,\beta_j$ and $D_{\mathrm{sum}}U_+=Q$ to within $2\times 10^{-93}$; these high-precision diagnostics do not assert norm-optimality of the padded completion.

\begin{figure}[tbp]
  \centering
  \includegraphics[width=0.92\textwidth]{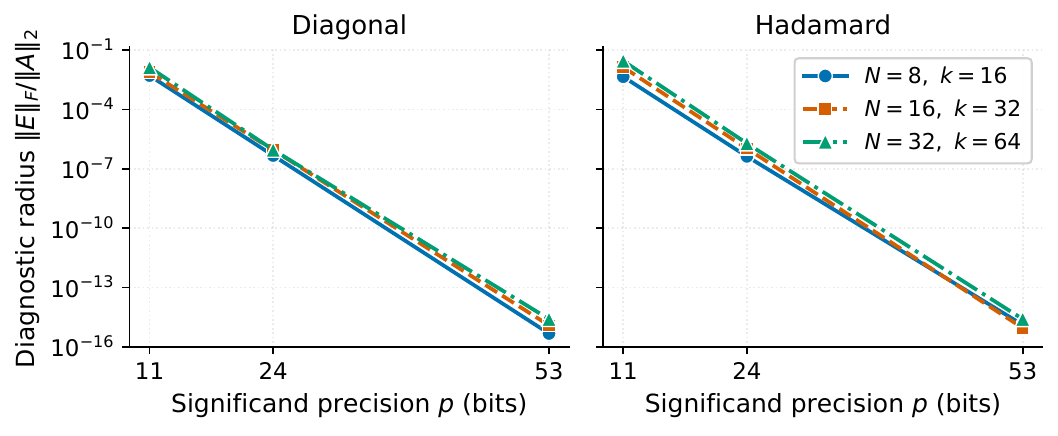}
  \caption{Normalized Frobenius perturbation radius $\norm{E}_F/\norm{A}$ at horizon $k=2N$ versus significand precision $p\in\{11,24,53\}$ for diagonal ($A_{\mathrm D}$) and dense Hadamard ($A_{\mathrm H}$) families.}
  \label{fig:precision}
\end{figure}

\begin{table}[tbp]
  \centering
  \footnotesize
  \setlength{\tabcolsep}{3.6pt}
  \caption{Outward 50-digit interval certificates for $\overline\delta>\norm{E}_F$ ($a=1$, $k=2N$, $r=5\overline\delta/4$, disjoint bands $2r<g=1/(4N)$) and exact-rational multi-band Chebyshev lower bounds on $\norm{P}=\norm{D}$ for raw columns under zero leakage. The balanced model for normalized columns has norm $\kappa_{\mathrm b}=\sqrt{2(2N+1)}$.}
  \label{tab:sweep-interval}
  \begin{tabular}{@{}crrlllc@{}}
    \toprule
    Fam. & $N$ ($k=2N$) & $p$ & Certified $\overline\delta$ & Width $2r$ (approx.) & Bound on $\norm{P}$ & $\kappa_{\mathrm b}$ \\
    \midrule
    D &  8 ($k=16$) & 11 & $5.21976468741\cdot 10^{-3}$ & $1.3049\cdot 10^{-2}$ & $>10^{34}$  & $5.831$ \\
    D &  8 ($k=16$) & 24 & $4.70402814508\cdot 10^{-7}$ & $1.1760\cdot 10^{-6}$ & $>10^{96}$  & $5.831$ \\
    D &  8 ($k=16$) & 53 & $4.64672180461\cdot 10^{-16}$ & $1.1617\cdot 10^{-15}$ & $>10^{231}$ & $5.831$ \\
    H &  8 ($k=16$) & 11 & $4.55581658634\cdot 10^{-3}$ & $1.1390\cdot 10^{-2}$ & $>10^{36}$  & $5.831$ \\
    H &  8 ($k=16$) & 24 & $4.26264839807\cdot 10^{-7}$ & $1.0657\cdot 10^{-6}$ & $>10^{96}$  & $5.831$ \\
    H &  8 ($k=16$) & 53 & $1.27193093058\cdot 10^{-15}$ & $3.1798\cdot 10^{-15}$ & $>10^{224}$ & $5.831$ \\
    D & 16 ($k=32$) & 24 & $8.96605546122\cdot 10^{-7}$ & $2.2415\cdot 10^{-6}$ & $>10^{190}$ & $8.124$ \\
    D & 32 ($k=64$) & 24 & $9.16915703547\cdot 10^{-7}$ & $2.2923\cdot 10^{-6}$ & $>10^{389}$ & $11.402$ \\
    \bottomrule
  \end{tabular}
\end{table}

\Cref{fig:precision} and \cref{tab:sweep-interval} highlight the structural contrast across precisions and horizons: in these runs, higher precision shrinks the certified band width $2r$ with unit round-off $u=2^{-p}$, which \emph{strengthens} the balanced controlled-leakage bounds of \cref{thm:balanced,thm:ritz-transfer} at mild norm $\kappa_{\mathrm b}=\sqrt{2(k+1)}$, while the measured defects and larger factors $(a/r)^k$ force zero-leak projection norms $\norm{P}$ exceeding $10^{34}$ ($p=11,k=16$), $10^{231}$ ($p=53,k=16$), and $10^{389}$ ($p=24,k=64$). Precision alone does not ensure a nonzero defect. Twelve additional $N=8$, $k=16$, $p=24$ runs test reduced norms and reference orthogonality on a dense orthogonally transformed family and a sparse tridiagonal family, including sparse and dense matvec comparisons; the dense target cluster has nominal minimum gap $10^{-4}$ and span $2\times10^{-4}$.

\section*{Conclusions}
Viewing finite-precision Lanczos trajectories as linear shadows of an exact lifted Hilbert-space process reconciles exact spectral theory with the repeated Ritz vectors observed after orthogonality loss. Structurally,~this viewpoint reveals a sharp dichotomy between strict band isolation and controlled cross-band leakage.

On~the idealistic side, Plato's Cave Theorem shows that one fixed scalar multiplication operator of minimal multiplicity realizes every admissible finite-horizon run---and arbitrary targets---with exact compression and zero cross-band leakage. Yet~this universality leaves physical Ritz directions unconstrained, and on floating-point runs strict zero leakage forces astronomical observation norms that amplify local round-off defects exponentially with horizon, even with infinite-dimensional eigenspaces.

Relaxing zero leakage at the physical perturbation-over-gap scale resolves this tension: a run-dependent finite balanced dilation restores mild observation conditioning while preserving exact compression, explaining why orthogonal lifted ghost vectors collapse onto nearly collinear physical approximations whenever residuals are small relative to spectral gaps and physical vector norms remain nondegenerate. Both~constructions operate on a complete finite recorded trajectory; they neither predict when ghosts appear nor establish causal continuation over an unbounded horizon, unifying recurrence, observation, compression, and leakage in one framework.

Perhaps the most important conclusion is philosophical---our stochastic world cannot be explained by a pure Plato's Cave model. The~existence of an ideal deterministic realm casting a noisy history as a linear shadow is mathematically appealing, yet insisting on strictly isolated shadows results in exponentially unstable observation maps once even microscopic perturbations appear. Any~well-conditioned bridge between ideal dynamics and noisy reality must therefore admit controlled coupling between ideal states, breaking Plato's model. The~world's imperfection is not merely a distortion on the cave wall, but a structural constraint on how the ideal projects~onto~the~observed.

\clearpage
\appendix
\section{Technical constructions and auxiliary results}\label{app:technical}

We first prove the four-subinterval scalar band-interpolation lemma invoked in the proof of \cref{thm:plato}.

\begin{lemma}[Scalar four-subinterval band interpolation]\label{lem:subinterval}
Let $I_i=[\lambda_i-r,\lambda_i+r]$ ($r>0$), let $\phi_1,\dots,\phi_m\in L^2(I_i,dt)$, and let $h_i^0\in\operatorname{span}\{\phi_1,\dots,\phi_m\}$ satisfy $\sigma_i:=\norm{h_i^0}_{L^2(I_i)}^2\le 1/5$. Then there exist unit functions $h_i,u_i\in L^2(I_i,dt)$ such that $\ip{h_i}{u_i}=0$, $\ip{h_i}{\phi_j}=\ip{h_i^0}{\phi_j}$ and $\ip{u_i}{\phi_j}=0$ ($1\le j\le m$), $\int_{I_i}t|h_i(t)|^2\,dt=\int_{I_i}t|u_i(t)|^2\,dt=\lambda_i$, and $\int_{I_i}t h_i(t)u_i(t)\,dt=0$.
\end{lemma}
\begin{proof}
Select four subintervals of $I_i$ with pairwise disjoint interiors:
\[
\begin{aligned}
  I_i^- &= [\lambda_i-3r/4,\lambda_i-r/4], & I_i^{0,-} &= [\lambda_i-r/4,\lambda_i-r/8],\\
  I_i^{0,+} &= [\lambda_i+r/8,\lambda_i+r/4], & I_i^+ &= [\lambda_i+r/4,\lambda_i+3r/4].
\end{aligned}
\]
For any positive-length subinterval $K\subset I_i$, the subspace $\mathcal{V}(K):=\operatorname{span}\{\phi_j|_K,\allowbreak\,(t\phi_j)|_K : 1\le j\le m\}$ of $L^2(K,dt)$ has dimension at most $2m<\infty=\dim L^2(K,dt)$. Choose unit functions $e_i^\pm\in L^2(I_i^\pm,dt)\cap\mathcal{V}(I_i^\pm)^\perp$ and $u_i^\pm\in L^2(I_i^{0,\pm},dt)\cap\mathcal{V}(I_i^{0,\pm})^\perp$, extended by zero to $I_i$. Because $h_i^0\in\operatorname{span}\{\phi_1,\dots,\phi_m\}$, both $h_i^0|_{K}$ and $(th_i^0)|_K$ lie in $\mathcal{V}(K)$, so $e_i^+,e_i^-,u_i^+,u_i^-$ have mutually disjoint supports and are orthogonal in $L^2(I_i,dt)$ to $\phi_1,\dots,\phi_m$, $h_i^0$, and $th_i^0$.

Put $d_i:=\int_{I_i}(t-\lambda_i)|h_i^0(t)|^2\,dt$ ($|d_i|\le r\sigma_i$), $\mu_i^+:=\int_{I_i^+}(t-\lambda_i)|e_i^+(t)|^2\,dt$ in $[r/4,3r/4]$, and $\mu_i^-:=\int_{I_i^-}(t-\lambda_i)|e_i^-(t)|^2\,dt$ in $[-3r/4,-r/4]$. Define
\[
  \omega_i^+ := \frac{-d_i - \mu_i^-(1-\sigma_i)}{\mu_i^+ - \mu_i^-}, \quad \omega_i^- := \frac{(1-\sigma_i)\mu_i^+ + d_i}{\mu_i^+ - \mu_i^-}, \quad h_i := h_i^0 + \sqrt{\omega_i^+}\,e_i^+ + \sqrt{\omega_i^-}\,e_i^-.
\]
Since $\mu_i^+\ge r/4$, $-\mu_i^-\ge r/4$, $|d_i|\le r\sigma_i$, and $\sigma_i\le 1/5$, both numerators are at least $\frac{r}{4}(1-\sigma_i)-r\sigma_i=\frac{r}{4}(1-5\sigma_i)\ge 0$ while $\mu_i^+-\mu_i^-\ge r/2>0$. Thus $\omega_i^\pm\ge 0$, $\omega_i^++\omega_i^-=1-\sigma_i$, and $\mu_i^+\omega_i^++\mu_i^-\omega_i^-=-d_i$, giving $\norm{h_i}^2=\sigma_i+\omega_i^++\omega_i^-=1$, while $\int_{I_i}(t-\lambda_i)|h_i(t)|^2\,dt$ equals $d_i+\mu_i^+\omega_i^++\mu_i^-\omega_i^-=0$. Likewise, with $\nu_i^\pm:=\int_{I_i^{0,\pm}}(t-\lambda_i)|u_i^\pm(t)|^2\,dt$ ($\nu_i^+\in[r/8,r/4]$, $\nu_i^-\in[-r/4,-r/8]$), setting
\[
  u_i := \sqrt{\frac{-\nu_i^-}{\nu_i^+ - \nu_i^-}}\,u_i^+ + \sqrt{\frac{\nu_i^+}{\nu_i^+ - \nu_i^-}}\,u_i^-
\]
gives $\norm{u_i}=1$, $\int_{I_i}(t-\lambda_i)|u_i(t)|^2\,dt=0$, and $\ip{h_i}{u_i}=\int_{I_i}t h_i(t)u_i(t)\,dt=0$ by disjoint support from $e_i^\pm$ and orthogonality to $\mathcal{V}(I_i^{0,\pm})$.
\end{proof}

Next, we record the two-step counterexample showing that even at $k=2$, a linear-in-error band radius $r\le M\tau\norm{A}$ is incompatible with a uniformly bounded zero-leak observation norm $\kappa$ as $\tau\to 0$.

\begin{proposition}[Two-step zero-leak obstruction]\label{prop:twostep}
For $A=\diag(-1,1)$ ($a=1$) and any $0<\tau\le 1/200$, there exists a two-step run with local residual norm $\norm{F}=\tau$ such that every self-adjoint realization satisfying $DE_i=\Pi_i D$ on $I_i=[\lambda_i-r,\lambda_i+r]$ ($0<r<1$) obeys $\norm{D}\,r^2\ge |2\tau-r^2|$ and $\norm{D}\,r^2\ge\tau$. Hence $r\le M\tau$ with fixed $M>0$ forces $\norm{D}\ge(M^2\tau)^{-1}\to\infty$ as $\tau\to 0$.
\end{proposition}
\begin{proof}
Set $q_1=(1,1)^T/\sqrt{2}$, $q_2=(-1,1)^T/\sqrt{2}$, $q_3=q_1$, $\alpha_1=\alpha_2=0$, $\beta_1=1$, and $\beta_2=\tau$, corresponding to $f_1=0$ and $f_2=-\tau q_1$ ($Aq_2=q_1=\beta_1 q_1+\beta_2 q_3+f_2$). For $\lambda_i=\pm 1$, $(Z_3-\lambda_i I_3)^2 e_1=(2,-2\lambda_i,\tau)^T$, giving $\ell_{i,2}=v_i^T Q(Z_3-\lambda_i I_3)^2 e_1=\tau/\sqrt{2}$ and $\tau_{i,2}(r)=v_i^T Q(2r^{-2}(Z_3-\lambda_i I_3)^2-I_3)e_1=(2\tau-r^2)/(\sqrt{2}\,r^2)$. Summing squares across both bands via \cref{thm:obstruction}(2) gives $\norm{D}\ge |2\tau-r^2|/r^2$ and $\norm{D}\ge\tau/r^2$.
\end{proof}

Finally, we show that on purely absolutely continuous self-adjoint spaces over $\Lambda$, relaxing band isolation avoids the $(a/r)^k$ obstruction of \cref{thm:obstruction}.

\begin{proposition}[Continuous smearing completion without moment-matrix inversion]\label{prop:continuous-balanced}
Let $\delta$ be an admissible certificate for a nonterminated $k$-step run, let $\eta>0$, put $r=\delta+\eta$, $\Lambda=\bigcup_{i=1}^N[\lambda_i-r,\lambda_i+r]$, and for any $V\in\R^{N\times m}$ set $M_V=\max(1,\norm{V}_2)$, $\alpha=\eta/(2(2a+r+\eta))<1/4$, and $\kappa_{\mathrm{ac}}=M_V/\alpha=2(2a+r+\eta)M_V/\eta$. Then there exist a real Hilbert space $\Hh_{\mathrm{ac}}$, a bounded self-adjoint operator $\Acal_{\mathrm{ac}}$ with purely absolutely continuous spectrum $\spec(\Acal_{\mathrm{ac}})=\Lambda$, an exact orthonormal Lanczos sequence $\widetilde\phi_1,\dots,\widetilde\phi_m$ reproducing $(\alpha_j,\beta_j)_{j=1}^k$, isometries $J_{\mathrm{ac}},L_{\mathrm{ac}}:\R^N\to\Hh_{\mathrm{ac}}$, and $D_{\mathrm{ac}}=\kappa_{\mathrm{ac}}J_{\mathrm{ac}}^*$, $P_{\mathrm{ac}}=L_{\mathrm{ac}}D_{\mathrm{ac}}$ ($D_{\mathrm{ac}}L_{\mathrm{ac}}=I_N$, $\norm{P_{\mathrm{ac}}}=\norm{D_{\mathrm{ac}}}=\kappa_{\mathrm{ac}}$) satisfying $D_{\mathrm{ac}}\widetilde\phi_j=V(:,j)$, $J_{\mathrm{ac}}^*\Acal_{\mathrm{ac}}J_{\mathrm{ac}}=L_{\mathrm{ac}}^*\Acal_{\mathrm{ac}}L_{\mathrm{ac}}=D_{\mathrm{ac}}\Acal_{\mathrm{ac}}L_{\mathrm{ac}}=A$, and $\norm{\Acal_{\mathrm{ac}}J_{\mathrm{ac}}-J_{\mathrm{ac}}A}<\eta$ (so when $r<g/2$ and $E_i^{\mathrm{ac}}=\mathbf{1}_{[\lambda_i-r,\lambda_i+r]}(\Acal_{\mathrm{ac}})$, $\norm{(I-E_i^{\mathrm{ac}})J_{\mathrm{ac}}v_i}<\eta/(g_i-r)$ for $N\ge2$, with zero leakage for $N=1$).
\end{proposition}
\begin{proof}
Let $w>0$ on $\Lambda$ be a representing density from \cref{prop:moments-known}, and take $\Hh_0=L^2(\Lambda,w\,dt)$ with multiplication $M_t$ and orthonormal polynomials $\phi_j=p_{j-1}$ ($1\le j\le m$). Since $X:=V/M_V$ satisfies $XX^T\preceq I_N$, choose an isometry $W_0:\R^N\to\{\phi_1,\dots,\phi_m\}^\perp$ and write $\Phi c=\sum_j c_j\phi_j$. The~map $J_0=\Phi X^T+W_0(I_N-XX^T)^{1/2}$ is an isometry with $J_0^*\phi_j=X(:,j)$. With~the defect $H_0:=J_0^* M_t J_0 - A$, the bound $\norm{M_t}\le a+r$ yields $\norm{H_0}\le 2a+r$ and $\norm{M_t J_0 - J_0 A}\le 2a+r$.

For any symmetric $S=\sum_{\ell=1}^N\mu_\ell u_\ell u_\ell^T\in\R^{N\times N}$ and $\eps_*>0$, let $\mathcal{K}(S,\eps_*)$ denote the triple consisting of the orthogonal direct sum $\bigoplus_{\ell=1}^N L^2([\mu_\ell-\eps_*,\mu_\ell+\eps_*],\frac{dt}{2\eps_*})$, multiplication by $t$, and the constant isometry $(\iota y)_\ell(t)=u_\ell^T y$, so $\iota^* M_t\iota=S$ and $\norm{M_t\iota-\iota S}=\eps_*/\sqrt{3}$. Put $\gamma=\alpha^2/(1-\alpha^2)$ and $A_{\mathrm c}=A-\gamma H_0$. Since~$\alpha\le 1/4$ and $\alpha(2a+r)<\eta/2$, we have $\gamma\norm{H_0}\le\frac{16}{15}\alpha^2(2a+r)$, which is less than $\frac{2}{15}\eta<\eta/6$. Hence~$(\Hh_1,M_1,J_1)=\mathcal{K}(A_{\mathrm c},\eta/2)$ and $(\Hh_2,M_2,W)=\mathcal{K}(A,\eta/2)$ have purely absolutely continuous spectra inside $\bigcup_i[\lambda_i-2\eta/3,\lambda_i+2\eta/3]\subset\Lambda$. On $\Hh_{\mathrm{ac}}=\Hh_0\oplus\Hh_1\oplus\Hh_2$ with $\Acal_{\mathrm{ac}}=M_t\oplus M_1\oplus M_2$, set $\widetilde\phi_j=(\phi_j,0,0)$, $J_{\mathrm{ac}}x=(\alpha J_0 x,\sqrt{1-\alpha^2}\,J_1 x,0)$, $W_{\mathrm{ac}}x=(0,0,Wx)$, $c_{\mathrm{ac}}=1/\kappa_{\mathrm{ac}}$, $D_{\mathrm{ac}}=J_{\mathrm{ac}}^*/c_{\mathrm{ac}}$, and $L_{\mathrm{ac}}=c_{\mathrm{ac}}J_{\mathrm{ac}}+\sqrt{1-c_{\mathrm{ac}}^2}\,W_{\mathrm{ac}}$. Direct block evaluation gives
\[
  J_{\mathrm{ac}}^*\Acal_{\mathrm{ac}}J_{\mathrm{ac}} = \alpha^2(A+H_0) + (1-\alpha^2)(A-\gamma H_0) = A,
\]
$L_{\mathrm{ac}}^*\Acal_{\mathrm{ac}}L_{\mathrm{ac}}=D_{\mathrm{ac}}\Acal_{\mathrm{ac}}L_{\mathrm{ac}}=A$, and for every unit $x\in\R^N$,
\[
  \norm{(\Acal_{\mathrm{ac}}J_{\mathrm{ac}}-J_{\mathrm{ac}}A)x}^2 \le \alpha^2(2a+r)^2 + \left(\frac{\eta}{2\sqrt{3}} + \gamma(2a+r)\right)^2 < \frac{\eta^2}{4} + \left(\frac{\eta}{2\sqrt{3}} + \frac{\eta}{6}\right)^2 < \eta^2.
\]
Spectral integration outside $[\lambda_i-r,\lambda_i+r]$ completes the proof.
\end{proof}

\section{Proofs and arithmetic assumptions for the certificates}\label{app:certificates}
This appendix separates standard ingredients from the adaptations in \cref{prop:finite-known,prop:moments-known}. The polynomial constants are derived here via Paige's triangular Gram commutator \cite[eqs.~(21)--(23)]{Paige1976}, the Gram identity \cite[Theorem~2.1 and eq.~(2.3)]{Paige2009}, and Chen's residual-exchange bounds \cite[Lemmas~5.5--5.6]{Chen2026}; the norm-preserving corner uses Davis's completion \cite[Existence Theorem, p.~3, and completion formula, p.~6]{Davis1984}.

\begin{proof}[Certificates in \cref{prop:finite-known}]
From $C^TQ^TQC=I-K^TK$ we obtain $\norm K\le1$, $\norm C\le2$, and (by telescoping) $U_+^TU_+=I$; $K^m=0$ gives $D_{\mathrm{sum}}U_+=Q$. Since~$U^TE=U^TA_0U-T_k$, $G$ is symmetric. For any $d\ge\norm E$, write $Q_d=(d^2I-G^2)^{1/2}$ and $K_d=E_\perp Q_d^\dagger$. The inequality $E_\perp^TE_\perp\preceq d^2I-G^2$ gives $K_dQ_d=E_\perp$ and $\norm{K_d}\le1$. The matrix $Z=[U\ K_d]$ is a contraction and
\[
 \Delta_d=-Z\begin{bmatrix}G&Q_d\\Q_d&-G\end{bmatrix}Z^T,
 \qquad \begin{bmatrix}G&Q_d\\Q_d&-G\end{bmatrix}^{\!2}=d^2I.
\]
Thus $\Delta_dU=-E$, $\rank\Delta_d\le2k$, and $\norm{\Delta_d}\le d$. At $d=\norm E$, the lower bound $\norm{\Delta_d}\ge\norm{\Delta_dU}=\norm E$ proves optimality. At $d>\norm E$ the corner is $E_\perp G(d^2I-G^2)^{-1}E_\perp^T$. Weyl's eigenvalue bound, obtained from the min--max principle \cite[Theorem~4.10]{Teschl2009}, supplies the spectral certificates.

For the explicit local bound, let $J_k=\col(I_k,0)$ and write $R_k,C_k,K_k$ for the leading $k\times k$ blocks of $R,C,K$. Set
$\underline T_kR_k-R\underline T_k=J_kM$.
The last row vanishes, $M$ is upper triangular, and symmetry of $Q_k^TAQ_k$ gives $M-M^T=Q_k^TF-F^TQ_k$. Its diagonal entries are $\pi_{j-1}-\pi_j$, where $\pi_j=\beta_jq_j^Tq_{j+1}$ and $\pi_0=0$. Hence~$\norm M_F^2\le4kp^2+2k(k-1)f^2=\mu^2$ and $\norm F\le\sqrt kf$.
Put $L_M=C_kMC_k$ and $D_0=0$, $D_{r+1}=D_rK_k+K_k^rL_M$. \mbox{Multiplication}~by $C$ and $C_k$ and induction give
$\underline T_kK_k^r-K^r\underline T_k=J_kD_r$, $\norm{D_r}\le4r\norm M$, and $D_{k+1}=0$ by nilpotence. Block $r$ of $E$ is
$FC_kK_k^r+Q_k(D_r-D_{r+1})$.
For~$r<k$ its norm is at most $2\norm F+4(2r+1)\sqrt k\norm M$; the last block is bounded by $4k\sqrt k\norm M$. Taking the stack norm and applying Minkowski's inequality with $\sum_{r=0}^{k-1}(2r+1)^2+k^2=k(4k^2+3k-1)/3$ establishes the final bound in \cref{eq:optcert}.

For Remark~\ref{rem:reduced-zero-block}, write each unit vector as $w=(\cos\vartheta)U\widehat x+(\sin\vartheta)\widehat z$ with unit $\widehat x,\widehat z$ and $\widehat z\perp\ran U$. Put $a_*=|\widehat x^TG\widehat x|$ and $b_*=|\widehat z^TE_\perp\widehat x|$. Then~$|w^T\Delta_0w|$ is at most $(a_*+\sqrt{a_*^2+4b_*^2})/2$ with $a_*^2+b_*^2\le\norm E^2$. Maximizing over this disk gives $2\norm E/\sqrt3$, attained at $k=1$, $a_*=\norm E/\sqrt3$, $b_*=\sqrt{2/3}\norm E$. Separately bounding $a_*\le\norm G$ and $b_*\le\norm{E_\perp}$ yields the first bound in Remark~\ref{rem:reduced-zero-block}; neither bound dominates the other.
\end{proof}

\paragraph{Kernel model}
Write $\operatorname{fl}$ for the computed result. Use the order $u_j=\operatorname{fl}(A\widehat q_j)$, $w_j=\operatorname{fl}(u_j-\beta_{j-1}\widehat q_{j-1})$, $\alpha_j=\operatorname{fl}(\widehat q_j^Tw_j)$, $z_j=\operatorname{fl}(w_j-\alpha_j\widehat q_j)$, followed by normalization. Assume matvec, dot, and subtraction $x-ty$ errors are bounded by $\varepsilon a\norm x$, $\varepsilon\norm x\norm y$, and $\varepsilon(\norm x+|t|\norm y)$, respectively; normalization returns $\beta>0$, $\beta\widehat q=z+\xi$ with $\norm\xi\le\varepsilon\norm z$ and $|\norm{\widehat q}^2-1|\le\varepsilon$, including the initial normalization.

\begin{proof}[Derivation of the a priori constant in \cref{prop:finite-known}]
Let $h=\sqrt{1+\varepsilon}<1.005$ and $\varepsilon\le1/(100k)$. Since $\norm{I-\widehat q_j\widehat q_j^T}\le1$, direct kernel-error expansion gives
$\norm{z_j}\le(1+5\varepsilon)\norm{w_j}$,
$\beta_j\le(1+2\varepsilon)\norm{z_j}$, and
$\norm{w_j}\le(1+\varepsilon)^{5/2}a+(1+\varepsilon)^{3/2}\beta_{j-1}$.
Thus $\beta_j\le(1+10\varepsilon)\beta_{j-1}+2a\le4ja$ by induction, and substitution yields $\norm{w_j}\le5ja$, $|\alpha_j|\le6ja$, $\norm{z_j}\le7ja$. This reproduces the coefficient-growth induction and constants in \cite[Lemma~3.1, proof Steps~3--4]{Chen2026}.
Eliminating the kernel errors gives $\norm{\widehat f_j}\le\varepsilon a\{(12+10h)j-(2-\varepsilon)h\}$, which is at most $22.05j\varepsilon a$.
Write $e_\alpha=\alpha_j-\widehat q_j^Tw_j$, $e_z=z_j-(w_j-\alpha_j\widehat q_j)$, $\xi=\beta_j\widehat q_{j+1}-z_j$, and $g_j=\norm{\widehat q_j}^2-1$. Then~$\beta_j\widehat q_j^T\widehat q_{j+1}$ equals $-e_\alpha-g_j\alpha_j+\widehat q_j^Te_z+\widehat q_j^T\xi$, whose magnitude is at most $\varepsilon ja(6+17h+6h^2)\le29.15j\varepsilon a$.
With $d_j=\norm{\widehat q_j}\ge\sqrt{0.99}$,
$|d_{j\pm1}/d_j-1|\le1.0076\varepsilon$ and
\[
 f_j=\widehat f_j/d_j+\beta_{j-1}(d_{j-1}/d_j-1)q_{j-1}
                +\beta_j(d_{j+1}/d_j-1)q_{j+1}
\]
(omitting the $j-1$ term when $j=1$) give $\norm{f_j}\le32j\varepsilon a$; dividing the adjacent-product bound by $d_jd_{j+1}\ge0.99$ gives $p\le30k\varepsilon a$.
Consequently, $\mu^2\le k^3(2048k+1552)\varepsilon^2a^2$, which is bounded by $2048k^3(k+1)\varepsilon^2a^2$. Substitution in \cref{eq:optcert} yields the claimed $64k^2(1+4\sqrt{2/3}\,k(k+1))\varepsilon a$.

For the stated machine-precision conversion, standard sequential dot products, axpy, and dense matvecs have bounds $\gamma_N$, $\gamma_2$, and $\gamma_N\rho(A)$ \cite[Lemma~3.1 and eqs.~(3.5), (3.11)--(3.12)]{Higham2002}. With $s=\operatorname{fl}(z^Tz)$, $\beta=\operatorname{fl}(\sqrt s)$, and $\widehat q_i=\operatorname{fl}(z_i/\beta)$, $\norm\xi\le u\norm z$. Put $g_*:=\gamma_{N+2}\le1/99$. Then $\norm{\widehat q}^2$ lies between $(1-u)^2/[(1+g_*)(1+u)^2]$ and $(1+u)^2/[(1-g_*)(1-u)^2]$. Both endpoints differ from one by at most $6g_*$: expanding $(1+6g_*)(1-g_*)^3-(1+g_*)^2$ and $(1-g_*)^2-(1-6g_*)(1+g_*)^3$ gives, respectively, $g_*(1-16g_*+17g_*^2-6g_*^3)\ge0$ and $g_*(1+16g_*+17g_*^2+6g_*^3)\ge0$. Thus $\varepsilon=6\gamma_{N+2}\rho(A)$ supplies the assumed bounds, in the absence of overflow and underflow.
\end{proof}

\begin{proof}[Positive full-support density in \cref{prop:moments-known}]
The probability moment body is full-dimensional by Vandermonde independence. A supporting hyperplane at a boundary point would give a nonzero polynomial of degree at most $2k$, non-negative on $\Lambda$, vanishing at all $k+1$ interior support points of $\mu$. Each zero has even multiplicity, which is impossible. Thus the moment vector is interior. Subtract a sufficiently small positive multiple of the uniform probability measure on $\Lambda$; after renormalization the remaining vector is still interior. The representing-measure theorem \cite[Theorem~2.5 and Corollary~3.1]{diDio2025} supplies a non-negative smooth density for this remainder, using smooth compactly supported Dirac approximations inside $\Lambda$. Adding back the uniform density makes it bounded below by a positive constant on $\Lambda$. Here smoothness is relative to the component intervals, not smoothness of zero extension across their endpoints. Moments through degree $2k$ determine the orthonormal polynomials through degree $k$ and all recorded coefficients, proving the proposition.
\end{proof}

\section*{Code and data availability}
All verification scripts, unit tests, recorded floating-point trajectories, exact-rational certificates, and figure-generation code are available at \url{https://github.com/lobpcg/math/tree/main/Inexact_Lanczos/Plato's_cave}.

\section*{Acknowledgments}
The author thanks Anne Greenbaum for viewing an earlier draft of the manuscript. In accordance with SIAM's editorial policy on artificial intelligence, the author discloses that generative AI tools (OpenAI ChatGPT and Google Gemini via Google Antigravity) were used under the author's direction to assist with literature checks, LaTeX editing, proof auditing, figure plotting, and Python verification scripts. The author reviewed and verified all mathematical statements, proofs, code, data, and references, and assumes full responsibility for all content.

\bibliographystyle{siamplain}
\bibliography{references}

\end{document}